\documentclass[11pt]{article}

\usepackage[T1]{fontenc}
\usepackage{lmodern}
\usepackage[letterpaper,margin=1in]{geometry}
\usepackage{microtype}
\usepackage{mathtools,amssymb,amsthm}
\usepackage{xcolor}
\usepackage{enumitem}
\usepackage[hidelinks]{hyperref}
\usepackage{needspace}

\newcommand{\Hh}{\mathcal H}

\newtheorem{maintheorem}{Theorem}

\theoremstyle{plain}
\newtheorem{theorem}{Theorem}[section]
\newtheorem{proposition}[theorem]{Proposition}
\newtheorem{lemma}[theorem]{Lemma}
\newtheorem{corollary}[theorem]{Corollary}

\theoremstyle{definition}
\newtheorem{definition}{Definition}[section]

\numberwithin{equation}{section}

\hypersetup{
  pdftitle={Dynamical Identifiability from Finite Koopman Representations: Revised Sections 1 and 2},
  pdfsubject={Revised introduction and identification framework}
}

\author{
    Derek DeSantis\thanks{\texttt{ddesantis@lanl.gov}}
    \quad  \quad
    Yen Ting Lin\thanks{\texttt{yentingl@lanl.gov}}
    \\[0.75em]
    \small \textsuperscript{\textasteriskcentered}
    \textit{Computational Physics and Methods Group (CAI-2),}\\
    \small \textit{Los Alamos National Laboratory, Los Alamos, NM, USA}
    \\[0.25em]
    \small \textsuperscript{\textdagger}
    \textit{Information Sciences Group (CAI-3),}\\
    \small \textit{Los Alamos National Laboratory, Los Alamos, NM, USA}
}

\date{\today}

\title{On the Dynamical Information Contained in Finite Koopman Models}
\date{}

\begin{document}

\maketitle

\begin{abstract}
Finite-dimensional approximations of the Koopman operator are widely
used to study dynamical systems from data. However, convergence of
these approximations to the full Koopman operator does not establish
which dynamical properties can be recovered from a fixed finite model.
In this work, we formulate a notion of dynamical identification for
measure-preserving transformations, asking whether transformations
within an admissible class that have identical finite Koopman models
necessarily agree on a given dynamical quantity.

We first show that a finite Koopman model determines the largest
Koopman-invariant subspace contained in its observable space and the
action of the Koopman operator on that subspace. These results yield
finite certificates for the failure of ergodicity and weak mixing,
as well as the identification of common compact rotation factors.
In contrast, we show that, for every prescribed finite-dimensional
observable space on the unit square, there exists a finite Koopman
model compatible with automorphisms of every finite nonnegative
Kolmogorov--Sinai entropy. This ambiguity persists even when finitely
many exact lagged compressions are retained. However, by restricting
the admissible class to generalized affine baker maps with a bounded
number of branches, we show that a fixed polynomial observable space
identifies entropy through the eigenvalues of the finite model.

Together, these results demonstrate that dynamical identification
depends jointly on the admissible class, the choice of observable
space, and the dynamical quantity of interest. This work advocates for a complementary
direction of research in Koopman theory centered on establishing
which questions about dynamical systems finite Koopman models can
answer, and under what assumptions their use is justified.
\end{abstract}

\section{Introduction}\label{sec:introduction}

Dynamical systems provide mathematical descriptions of processes that evolve in time.  In discrete time, a system is described by a state space $X$ and an evolution map $T:X\to X$. Starting from $x\in X$, the iterates $x,T(x),T^2(x),\ldots$ describe its trajectory, or the evolution of the state $x$ over time. Questions about these trajectories lead to questions about the system as a whole: whether the state space decomposes into invariant regions, whether observations retain correlations over long times, and how much complexity the dynamics generate. These dynamical properties are central to distinguishing systems on both mathematical and physical grounds. Understanding such properties, rather than only predicting the next state, is one reason to seek mathematical representations of the dynamics.

Studying these properties directly can be challenging, particularly when the state space $X$ or the evolution map $T$ is inaccessible. An alternative is to study the system through its observables. An observable is a scalar-valued function $f:X\to\mathbb C$, whose evolution after one step is given by $f\circ T$. Let $\mathcal H$ denote a space of observables, typically a Hilbert space, chosen so that composition with $T$ maps $\mathcal H$ into itself. The assignment $K_T:\mathcal H\to\mathcal H$, given by $K_Tf:=f\circ T$, defines a linear operator, even when $T$ is nonlinear. This operator, known as the \textit{Koopman operator}, provides a way to study the dynamical system $(X,T)$ through the evolution of observables rather than the evolution of states~\cite{Koopman1931,Mezic2005}.

In this work, we consider measure-preserving transformations on a fixed probability space $(X,\mathcal B,\mu)$ and take $\mathcal H=L^2(X,\mu)$, the Hilbert space of square-integrable observables \footnote{A measure-preserving dynamical system consists of a probability space $(X,\mathcal B,\mu)$ and a measurable map $T:X\to X$ satisfying $\mu(T^{-1}(A))=\mu(A)$ for all $A\in\mathcal B$. Strictly speaking, elements of $L^2(X,\mu)$ are equivalence classes of square integrable functions modulo equality $\mu$-almost everywhere. We refer to these classes as observables, with all identities understood in the almost-everywhere sense.}. Measure preservation ensures that $K_T$ is an isometry, satisfying $\|K_Tf\|=\|f\|$ for every $f\in\mathcal H$. The Koopman operator provides tools from operator and spectral theory available for studying the dynamics. For example, an eigenfunction satisfying $K_Tf=\lambda f$ evolves according to $K_T^nf=\lambda^nf$. More generally, ergodicity and weak mixing have exact characterizations in terms of Koopman eigenfunctions~\cite{Walters1982}. Such connections allow dynamical properties to be studied through the structure of an operator, without requiring the explicit reconstruction and analysis of the underlying evolution map.

The use of Koopman operators has grown with data-driven methods that approximate their action from observed trajectories~\cite{BruntonEtAl2022,Mezic2005}. Dynamic mode decomposition (DMD) fits finite-dimensional linear dynamics to consecutive observations, while extended DMD (EDMD) uses a prescribed finite-dimensional space of observables~\cite{Schmid2010,WilliamsEtAl2015}. Fix such a space $V\subset\Hh$, and let $P_V$ denote the orthogonal projection onto $V$. The \emph{exact finite Koopman model} is the finite-dimensional operator obtained by compressing $K_T$ to $V$:
\[
K_V(T):=P_VK_T|_V:V\longrightarrow V.
\]
Under suitable sampling assumptions, EDMD approximations converge to this operator as the number of observations increases~\cite{KlusKoltaiSchutte2016,KordaMezic2018}. Moreover, for nested spaces $V_N$ whose union is dense in $\Hh$, the extended compressions $P_{V_N}K_TP_{V_N}$ converge strongly to $K_T$ as $N\to\infty$~\cite{KordaMezic2018}.

While the full Koopman operator $K_T$ encodes the dynamical properties of the underlying system, in practical applications, both the number of observations and the dimension of the observable space are necessarily finite. In the complete absence of sampling error, the best approximation available on a fixed finite-dimensional space \(V \subset \mathcal H\) is the exact finite Koopman model \(K_V(T)\). Although convergence results justify approximating $K_T$ through finite-dimensional models, they do not establish whether a given dynamical property can be adequately recovered from any fixed finite model,  or whether its recovery requires passing to the infinite-dimensional limit. This raises the central question of the paper: \emph{which dynamical properties can be identified from a prescribed finite Koopman model, and under what assumptions on the underlying system?}

This question is related to work on the reliable computation of Koopman spectral information. For example, ergodic-theoretic approaches to DMD yield convergent procedures for computing Koopman eigenfunctions and eigenvalues under suitable assumptions~\cite{ArbabiMezic2017}, while spectral measures may be approximated from observable correlations~\cite{KordaPutinarMezic2020}. Residual dynamic mode decomposition provides a means of detecting spectral pollution and obtaining verified spectral approximations~\cite{ColbrookTownsend2024}. Recent work establishes both convergence guarantees and fundamental limitations for data-driven Koopman spectral learning, depending on the class of underlying dynamical systems~\cite{ColbrookMezicStepanenko2026}. Our question is distinct: rather than asking whether spectral information can be recovered by a convergent procedure as more data or observables become available, we ask what dynamical information is determined by a single prescribed finite representation, even in the absence of approximation error.

To formalize this question, fix an admissible class $\mathcal C$ of measure-preserving transformations on $(X,\mathcal B,\mu)$, and let $q:\mathcal C\to\mathcal Q$ denote a dynamical quantity. Such a quantity may be a numerical invariant, such as entropy, an indicator of a property such as ergodicity, or a dynamical structure associated with the prescribed observables. For a fixed finite-dimensional space $V\subset\Hh$, we ask whether
\[
K_V(T)=K_V(S)\quad\Longrightarrow\quad q(T)=q(S).
\]
This question can be considered at two levels. For a given $T\in\mathcal C$, does the implication hold for every $S\in\mathcal C$, so that $K_V(T)$ determines $q(T)$? More strongly, does it hold for every pair $S,T\in\mathcal C$, so that $V$ determines $q$ throughout the class? These questions address which conclusions about the underlying dynamics can be justified from a finite Koopman model. If two admissible systems have the same compression but different values of $q$, then the finite model alone cannot determine $q$, even when it is known exactly.

The answer depends crucially on the choice of admissible class $\mathcal C$. Suppose that $S,T\in\mathcal C$ satisfy $K_V(T)=K_V(S)$ but $q(T)\neq q(S)$. Then their common finite model cannot distinguish between the two values of $q$, and identification fails on $\mathcal C$. However, this ambiguity may be resolved by restricting the admissible class. Additional assumptions on the dynamics may exclude competing transformations, allowing the same finite model to determine a property that was previously undetermined. Thus, identification depends not only on the information contained in the finite Koopman model, but also on the restrictions imposed on the underlying dynamical system. Our goal is to understand this relationship between the admissible class $\mathcal C$ and the dynamical properties that can be identified from finite Koopman models.

\subsection{Main results}\label{subsec:main-results}
We summarize our principal results below, deferring their full statements, proofs, and additional consequences to the corresponding sections.

\paragraph{Identification of invariant observable dynamics.}
Our first result concerns the dynamical information that can be identified under no assumptions beyond measure preservation. For a finite-dimensional space $V\subset\Hh$, let $W_V(T)$ denote the largest $K_T$-invariant subspace contained in $V$.

\begin{maintheorem}[Identification of invariant observable dynamics; Theorems~\ref{thm:invariant-identification},~\ref{thm:common-rotation}]
Let $T,S$ be measure-preserving transformations. If
$K_V(T)=K_V(S)$, then
\[
W_V(T)=W_V(S)=:W,
\qquad K_T|_W=K_S|_W.
\]
If $T$ is ergodic and $W\neq\{0\}$, the observables in $W$
generate a common compact rotation factor of the two systems,
with the same factor map.
\end{maintheorem}
The key observation is that eigenfunctions of the finite compression with eigenvalues on the unit circle are genuine  eigenfunctions of the full Koopman operator. Moreover, these eigenfunctions span the largest Koopman-invariant subspace contained in $V$, providing an explicit means of recovering $W_V(T)$ from the finite model. These eigenfunctions also provide exact conclusions about the dynamics.  Namely, nonconstant invariant eigenfunctions certify failure of ergodicity, while nonconstant eigenfunctions with unit-modulus eigenvalues certify failure of weak mixing (Corollary~\ref{cor:ergodicity-mixing}). Thus, particular finite models can determine dynamical properties even when those properties are not identified throughout the admissible class.

\paragraph{Entropy ambiguity on a broad class.}
We next consider whether a prescribed finite-dimensional space can identify a dynamical quantity throughout a broad class. Our example is Kolmogorov--Sinai entropy, denoted $h_\mu(T)$.

\begin{maintheorem}[Entropy ambiguity; Theorem~\ref{thm:universal-entropy-ambiguity}]
Let $X=[0,1)^2$ with Lebesgue measure. For every
finite-dimensional $V\subset L^2(X,\mu)$, there exists an
operator $M_V:V\to V$ such that, for every $h\in[0,\infty)$,
there is a measure-preserving automorphism $T_h$ satisfying
\[
K_V(T_h)=M_V,
\qquad h_\mu(T_h)=h.
\]
\end{maintheorem}
Thus, no finite-dimensional observable space identifies entropy throughout the class of finite-entropy automorphisms of the square.  Moreover, we establish how topologically ``common'' this such an operator $M_V$ is.  In particular, we show that every model in the relative interior of a particular convex family of finite Koopman models is compatible with every finite nonnegative entropy value  (Corollary~\ref{cor:relative-interior-entropy}). This ambiguity persists even when finitely many exact lagged compressions are retained (Corollary~\ref{cor:lagged-entropy}), demonstrating that the obstruction is not simply a consequence of restricting attention to one-step correlations.

\paragraph{Entropy identification under geometric restrictions.}
Finally, we show that entropy identification can become possible when additional structure is imposed on the admissible class. Let
$\mathcal B_r$ denote the class of generalized affine baker maps with at most $r$ branches, where the number and widths of the branches are not prescribed.

\begin{maintheorem}[Entropy identification on the baker class; Theorem~\ref{thm:baker-entropy-identification}]
For $r\geq 2$, let
\[
V_r=\operatorname{span}\{1,x,\ldots,x^{r-1}\}
\subset L^2([0,1)^2,\mu).
\]
Then the spectrum of the finite Koopman model $K_{V_r}(B)$,
counted with algebraic multiplicity, determines the multiset
of branch widths of every $B\in\mathcal B_r$. Consequently,
$V_r$ identifies entropy throughout $\mathcal B_r$.
\end{maintheorem}
The identification mechanism follows from the fact that the  eigenvalues of the compression are power sums of the branch widths, from which the widths themselves can be recovered.  Notably, for nontrivial baker maps, $V_r$ is not Koopman invariant, and the nonconstant compression eigenvalues lie strictly inside the unit disk. Unlike the first result, their significance comes from the restrictions on the admissible class, rather than from their correspondence to genuine Koopman eigenvalues.

We further show that the polynomial space $V_r$ is not necessary for identification. Identifying observable spaces of smaller dimension can be constructed, with a single complex-valued observable sufficing to identify entropy on the class of baker maps with at most three branches (Proposition~\ref{prop:baker-reduced-dimension}). Conversely, there exist arbitrarily large finite-dimensional observable spaces that fail to identify entropy even on the two-branch class. Thus, the choice of observable space, rather than its dimension alone, is central to identification. Together, these results demonstrate how both the observable space and the admissible class govern which dynamical properties can be identified from finite Koopman models.

\subsection{Paper structure}

The paper is organized as follows. Section~2 introduces finite Koopman models, formalizes the notion of dynamical identification on an admissible class, and reviews the dynamical notions used throughout the paper. Section~3 establishes the identification of invariant observable dynamics, with consequences for ergodicity, weak mixing, and compact rotation factors. Section~4 establishes the ambiguity of entropy on the class of finite-entropy automorphisms of the square. Section~5 shows that entropy can instead be identified on the class of generalized affine baker maps and examines the role of the choice and dimension of the observable space. Finally, Section~6 discusses the implications of these results, presents several open problems, and outlines a broader research direction centered on establishing the uses and limitations of finite Koopman models.

\section{Identification from finite Koopman models}\label{sec:identification}

\subsection{Measure-preserving transformations and finite Koopman models}

Throughout, let $(X,\mathcal B,\mu)$ be a probability space and let $\mathcal H=L^2(X,\mu)$. We denote by $\operatorname{MP}(X,\mu)$ the class of measure-preserving transformations on $X$, and by $\operatorname{Aut}(X,\mu)$ the subclass of measure-preserving automorphisms. It is well known that if $T \in \operatorname{MP}(X,\mu) $ then $K_T$ is an
isometry on $\mathcal H$, and if $T \in \operatorname{Aut}(X,\mu)$ $K_T$ is unitary~\cite{Walters1982,VianaOliveira2016}.

Let $V\subset\mathcal H$ be a finite-dimensional subspace, $P_V:\mathcal H\to V$ denote the orthogonal projection onto $V$, and $A|V$ denote the restriction of the operator $A$ to $V$. Recall that the \emph{exact finite Koopman model} associated with $V$ is the operator
\[
K_V(T)=P_VK_T|_V:V\longrightarrow V.
\]
If $\{\varphi_1,\ldots,\varphi_N\}$ is an orthonormal basis of $V$, then the matrix representation of $K_V(T)$ has entries
\[
[K_V(T)]_{ij}
=\langle K_T\varphi_j,\varphi_i\rangle
=\int_X\varphi_j(T(x))\overline{\varphi_i(x)}\,d\mu(x).
\]
Thus, the finite model is determined by a finite collection of one-step correlations between observables. In particular,
for any $S,T\in\operatorname{MP}(X,\mu)$,
\[
K_V(T)=K_V(S)
\quad\Longleftrightarrow\quad
\langle K_Tf,g\rangle=\langle K_Sf,g\rangle
\quad\text{for all }f,g\in V.
\]
This characterization provides a useful means of comparing finite models without requiring the full Koopman operators to agree.  We use these computations throughout the text to provide matrix representations of $K_V(T)$.

Since $K_T$ is an isometry and $P_V$ is an orthogonal projection, $K_V(T)$ is a contraction. More precisely, for every $f\in V$, we have
\[
\|f\|^2
=
\|K_V(T)f\|^2
+
\|(I-P_V)K_Tf\|^2.
\]
Consequently, $\|K_V(T)f\|=\|f\|$ if and only if $K_Tf\in V$. This identity distinguishes observable dynamics that remain in $V$ from those whose evolution has a component outside $V$, and will be used throughout the text.

\subsection{Identification of dynamical quantities}

Let $\mathcal C\subseteq\operatorname{MP}(X,\mu)$ be an admissible class of measure-preserving transformations, and let $q:\mathcal C\to \mathcal Q$ denote a dynamical quantity. For a fixed finite-dimensional space $V\subset\mathcal H$, define the \emph{compatibility class} of $T\in\mathcal C$ by
\[
\mathcal F_V(T)
:=
\{S\in\mathcal C:K_V(S)=K_V(T)\}.
\]
Thus, $\mathcal F_V(T)$ consists of all admissible transformations that are indistinguishable from $T$ through their finite
Koopman models on $V$.

\begin{definition}
Let $T\in\mathcal C$. We say that $q$ is \emph{identified at $T$} by $V$ if
\[
q(S)=q(T)
\qquad\text{for every }S\in\mathcal F_V(T).
\]
More strongly, we say that $V$ \emph{identifies $q$ throughout $\mathcal C$} if $q$ is identified at every $T\in\mathcal C$.
\end{definition}

That is, a dynamical quantity \(q\) is identified at \(T\) if every system \(S\in\mathcal C\) satisfying \(K_V(S)=K_V(T)\) also satisfies \(q(S)=q(T)\).  In other words, all the finite models which agree with $K_V(T)$ on $V$ have the same dynamical value, so that it can be recovered from the finite model. Identification at a particular \(T\) need not hold for every system in \(\mathcal C\). When it does, we say that \(q\) is identified throughout \(\mathcal C\).  Note that both of these definitions have the dependence on the class of admissible systems $\mathcal C$. 

We note the particular dependence on the subspace $V \subset \mathcal H$ for identification of a dynamical quantity $q$. An elementary but important observation is that enlarging the observable space
cannot destroy identification. Once a finite-dimensional space identifies a dynamical quantity, every finite-dimensional space containing it also identifies that quantity.

\begin{proposition}[Monotonicity of identification]
\label{prop:identification-monotonicity}
Let $\mathcal C\subseteq\operatorname{MP}(X,\mu)$ be an
admissible class, and let $q:\mathcal C\to Q$ be a
dynamical quantity. Suppose $V\subseteq W\subseteq\mathcal H$
are finite-dimensional subspaces. If $V$ identifies $q$
at $T\in\mathcal C$, then $W$ also identifies $q$ at $T$.
Consequently, if $V$ identifies $q$ throughout
$\mathcal C$, then so does $W$.
\end{proposition}

\begin{proof}
Since $V\subseteq W$, we have $P_VP_W=P_V$.
Thus, for every $S\in\mathcal C$,
\[
    K_V(S)=P_VK_W(S)|_V.
\]
In particular, if $K_W(S)=K_W(T)$, then
$K_V(S)=K_V(T)$. If $V$ identifies $q$ at $T$,
this implies $q(S)=q(T)$, proving the first
assertion. The second follows by applying the
first to every $T\in\mathcal C$.
\end{proof}

The converse need not hold: additional observables may distinguish transformations that are indistinguishable on a smaller space. The proposition does not imply that an arbitrary space of the same or larger dimension will identify the quantity.

\subsection{Eigenfunctions, rotation factors, and entropy}

Here we recall dynamical properties which we shall study for identifability throughout the text. Let $T\in\operatorname{MP}(X,\mu)$. A measurable set $A\in\mathcal B$ is \emph{$T$-invariant} if $\mu(T^{-1}A\triangle A)=0$, where $\triangle$ denotes the symmetric difference. The transformation $T$ is \emph{ergodic} if every $T$-invariant set has measure zero or one. More strongly, $T$ is \emph{weakly mixing} if the product transformation $T\times T$ is ergodic on $(X\times X,\mathcal B\otimes\mathcal B,\mu\otimes\mu)$ \cite{Walters1982}. Ergodicity ensures that long-time averages of integrable observables agree almost everywhere with their spatial averages, connecting the behavior of individual trajectories to the statistical properties of the system (the Birkhoff ergodic theorem; see~\cite[Chapter~3]{VianaOliveira2016}). Weak mixing is a stronger property, requiring the Ces\`aro averages of the absolute values of centered correlations to tend to zero ~\cite{Walters1982,VianaOliveira2016}.

Recall that a nonzero observable $f\in\mathcal H$ is a \emph{Koopman eigenfunction} with eigenvalue $\lambda\in\mathbb C$ if
\[
K_Tf=\lambda f.
\]
Since $K_T$ is an isometry, every eigenvalue satisfies $|\lambda|=1$. Ergodicity and weak mixing admit characterizations in terms of Koopman eigenfunctions \cite{Walters1982}:
\[
T\text{ is ergodic}
\quad\Longleftrightarrow\quad
\ker(K_T-I)=\operatorname{span}\{1\},
\]
and
\[
T\text{ is weakly mixing}
\quad\Longleftrightarrow\quad
K_T\text{ has no nonconstant eigenfunctions}.
\]
Moreover, if $T$ is ergodic and $f$ is an eigenfunction, then $|f|$ is constant almost everywhere. Every nonzero eigenfunction may therefore be normalized so that $|f|=1$ almost everywhere. Such eigenfunctions are closely related to the following dynamical structures.

\begin{definition}
A \emph{compact rotation factor} of a measure-preserving system $(X,\mathcal B,\mu,T)$ consists of a compact abelian group $G$, an element $a\in G$, and a measurable map $\pi:X\to G$ satisfying
\[
\pi_*\mu=m_G,
\qquad
\pi\circ T=R_a\circ\pi,
\]
where $R_a:G\to G$ is the rotation $R_a(g)=ag$, and
$m_G$ denotes the normalized Haar measure on $G$ \footnote{The Haar measure is the unique Borel probability measure invariant
under translation by every element of $G$. On the unit circle $\mathbb T$, normalized Haar measure is normalized Lebesgue measure, while on a finite group it is uniform counting measure. See~\cite[Section~6.3]{VianaOliveira2016}.}. The notation $\pi_*\mu$ denotes the pushforward measure,
defined by
\[
(\pi_*\mu)(B)=\mu(\pi^{-1}(B))
\]
for every Borel set $B\subseteq G$.
\end{definition}

A factor describes a reduced dynamical system whose evolution is determined independently of the full system. The relation $\pi\circ T=R_a\circ\pi$ means that the factor state $\pi(x)$ evolves autonomously under the rotation $R_a$. The factor map $\pi$ need not be injective, so the factor may describe only part of the underlying dynamics. Compact rotation factors are particularly useful because they describe familiar dynamics, such as periodic and quasiperiodic motion on circles and tori. Identifying such factors allows these simpler components to be studied independently, even when the full system exhibits substantially more complicated behavior.

Koopman eigenfunctions provide a natural construction of compact rotation factors, as in the classical theory of ergodic systems with discrete spectrum~\cite{HalmosVonNeumann1942,VianaOliveira2016}. Suppose $T$ is ergodic and $f_1,\ldots,f_d$ are normalized eigenfunctions with eigenvalues $\lambda_1,\ldots,\lambda_d$. Define
\[
\pi:X\longrightarrow\mathbb T^d,
\qquad
\pi(x)=(f_1(x),\ldots,f_d(x)),
\]
where $\mathbb T$ denotes the unit circle.  Here $\mathbb T^d$ is regarded as a compact abelian group under coordinatewise multiplication.   The eigenfunction identities imply
\[
\pi(T(x))
=
(\lambda_1 f_1(x),\ldots,\lambda_d f_d(x)).
\]
Thus, the observables evolve exactly by a fixed rotation on the torus $\mathbb T^d$. However, the resulting factor need not be the full torus. Relations among the eigenfunctions may constrain their joint values to a proper subset of $\mathbb T^d$. In Section 3.3, we show that these observables generate a rotation factor on a compact subgroup of $\mathbb T^d$, after a suitable change of coordinates.

Finally, we recall the definition of measure-theoretic entropy. A \emph{finite measurable partition} $\mathcal P$ of $X$ is a finite collection of pairwise disjoint measurable sets whose union is $X$, up to sets of measure zero. Its Shannon entropy is
\[
H_\mu(\mathcal P)
=-\sum_{A\in\mathcal P}\mu(A)\log\mu(A),
\]
where $0\log 0=0$. The entropy of $T$ relative to $\mathcal P$ is
\[
h_\mu(T,\mathcal P)
=
\lim_{n\to\infty}\frac{1}{n}
H_\mu\left(
\bigvee_{k=0}^{n-1}T^{-k}\mathcal P
\right),
\]
where the join denotes the common refinement of the partitions $T^{-k}\mathcal P$. The \emph{Kolmogorov--Sinai entropy} of $T$ is
\[
h_\mu(T)
=
\sup_{\mathcal P}h_\mu(T,\mathcal P),
\]
where the supremum is taken over all finite measurable partitions of $X$ \cite{Walters1982}. A finite partition $\mathcal P$ is generating for an automorphism $T$ if the partitions $T^{-n}\mathcal P$, $n\in\mathbb Z$, generate the $\sigma$-algebra modulo null sets. For a noninvertible transformation, we use the corresponding one-sided condition with $n\geq 0$. The Kolmogorov--Sinai generator theorem states that for such a finite generating partition,
\[
    h_\mu(T)=h_\mu(T,\mathcal P)
\]
See~\cite[Section~9.2]{VianaOliveira2016} and~\cite{Walters1982} for more details.

The partition $\mathcal P$ represents a finite-resolution observation of the state, and its successive refinements distinguish states according to their observed trajectories. Thus, $h_\mu(T,\mathcal P)$ measures the asymptotic rate at which information is generated by repeated observations, while $h_\mu(T)$ takes the supremum over all finite-resolution observations. In this sense, measure-theoretic entropy quantifies the complexity of the dynamics through the rate of information production, rather than the uncertainty associated with a single observation.

\subsection{A simple example}

We illustrate how a dynamical quantity may be identified at
individual transformations without being identified throughout
an admissible class. Let $X=\mathbb T$ be the unit circle
equipped with normalized Lebesgue measure, and take
$\mathcal C=\operatorname{MP}(\mathbb T,\mu)$.
Consider the observable space
\[
V=\operatorname{span}\{1,z\}\subset L^2(\mathbb T,\mu).
\]
For $\alpha\in[0,1)$ and integers $m\geq 2$, define the
rotations and expanding maps
\[
R_\alpha(z)=e^{2\pi i\alpha}z,
\qquad
E_m(z)=z^m.
\]
Since
\[
K_{R_\alpha}z=e^{2\pi i\alpha}z,
\qquad
K_{E_m}z=z^m,
\]
and $z^m$ is orthogonal to $V$ for $m\geq 2$,
their finite Koopman models, expressed in the
orthonormal basis $\{1,z\}$, are
\[
K_V(R_\alpha)
=
\begin{pmatrix}
1&0\\
0&e^{2\pi i\alpha}
\end{pmatrix},
\qquad
K_V(E_m)
=
\begin{pmatrix}
1&0\\
0&0
\end{pmatrix}.
\]

First, suppose that $S\in\mathcal C$ satisfies
$K_V(S)=K_V(R_\alpha)$. Then
\[
P_VK_Sz=e^{2\pi i\alpha}z.
\]
Since $K_S$ is an isometry, the equality
$\|P_VK_Sz\|=\|K_Sz\|$ implies that
$K_Sz=e^{2\pi i\alpha}z$. Consequently,
$S=R_\alpha$ almost everywhere.
Thus, the finite model identifies the transformation
$R_\alpha$ itself, up to equality almost everywhere,
and therefore identifies its entropy.

In contrast, all the expanding maps $E_m$, $m\geq 2$,
have the same finite Koopman model, despite having
different entropies. To see this, identify $\mathbb T$
with $[0,1)$ through $z=e^{2\pi i x}$, so that
$E_m$ becomes $x\mapsto mx\pmod 1$.
Consider the partition
\[
\mathcal P_m
=
\left\{
\left[\frac{j}{m},\frac{j+1}{m}\right):
j=0,\ldots,m-1
\right\}.
\]
For each $n\geq 1$, the refinement
\[
\bigvee_{k=0}^{n-1}E_m^{-k}\mathcal P_m
\]
consists of $m^n$ intervals of equal measure $m^{-n}$.
Consequently,
\[
H_\mu\left(
\bigvee_{k=0}^{n-1}E_m^{-k}\mathcal P_m
\right)
=
-m^n\cdot m^{-n}\log(m^{-n})
=
n\log m,
\]
and hence
\[
h_\mu(E_m,\mathcal P_m)=\log m.
\]
The successive refinements of $\mathcal P_m$ generate the Borel $\sigma$-algebra modulo null sets. By the generator theorem recalled in
Section~2.3, $h_\mu(E_m)=\log m$. In particular,
\[
K_V(E_2)=K_V(E_3),
\qquad
h_\mu(E_2)=\log 2\neq\log 3=h_\mu(E_3).
\]
Thus, entropy is identified at each rotation
$R_\alpha$, but is not identified throughout
$\mathcal C$.

\section{Identification of invariant observable dynamics}
\label{sec:invariant-dynamics}

We first consider what dynamical information can be identified without imposing assumptions beyond measure preservation. Fix a finite-dimensional observable space $V\subset\mathcal H$, and take the admissible class to be $\mathcal C=\operatorname{MP}(X,\mu)$. We show that the finite Koopman model determines the observable dynamics that remain entirely within $V$, and that this information is shared by every transformation with the same finite model. We then examine the consequences for ergodicity, weak mixing, and compact rotation factors.

\subsection{The invariant part of a finite Koopman model}

Recall from Section~2.1 that $K_V(T)$ is a contraction and that equality of the norms $\|K_V(T)f\|=\|f\|$ holds precisely when $K_Tf\in V$. In particular, an eigenfunction of the finite model with an eigenvalue on the unit circle cannot have any component of its evolution outside $V$. This is a consequence of the isometric structure of the full Koopman operator $K_T$, and is closely related to the classical decomposition of a contraction into its unitary and completely nonunitary parts~\cite{SzNagyEtAl2010}.

\begin{lemma}[Peripheral eigenfunctions]
\label{lem:peripheral-lifting}
Let $T\in\operatorname{MP}(X,\mu)$ and let $V\subset\mathcal H$ be finite-dimensional. Write $A=K_V(T)$. For every $\lambda\in\mathbb T$,
\[
\ker(A-\lambda I)=V\cap\ker(K_T-\lambda I).
\]
Thus, every eigenfunction of $A$ with an eigenvalue of modulus one is a Koopman eigenfunction with the same eigenvalue.
\end{lemma}

\begin{proof}
Suppose $f\in V$ satisfies $Af=\lambda f$ with $|\lambda|=1$. Since $K_T$ is an isometry,
\[
\|P_VK_Tf\|=\|Af\|=\|\lambda f\| = \|f\|=\|K_Tf\|.
\]
The norm identity from Section~2.1 implies that $K_Tf\in V$. Hence $K_Tf=P_VK_Tf=Af = \lambda f$, so $\ker(A-\lambda I)\subseteq V\cap\ker(K_T-\lambda I)$.  Conversely, if $f\in V$ and $K_Tf=\lambda f$, then $Af=P_VK_Tf=\lambda f$ so equality holds.
\end{proof}

The lemma identifies individual Koopman eigenfunctions in $V$. We next consider the full subspace on which the Koopman operator acts without leaving $V$. For $T\in\operatorname{MP}(X,\mu)$, define
\[
W_V(T):=\bigl\{f\in V:K_T^n f\in V\text{ for every }n\geq 0\bigr\}.
\]
This is the largest $K_T$-invariant subspace contained in $V$. Note that if $f \in V$ and $f$ is an eigenfunction of $K_T$, then $f \in W_V(T)$. The problem of finding the maximal Koopman-invariant subspace contained in a prescribed observable space has been studied in the context of data-driven algorithms, including symmetric subspace decomposition~\cite{HaseliCortes2022} and recursive forward-backward EDMD~\cite{HaseliCortes2025}. Here, our interest is in whether this subspace and the restriction of the Koopman operator to it are determined by the single exact compression $K_V(T)$. The following theorem characterizes $W_V(T)$, and shows that both this subspace and the action of $K_T$ on it are determined by the finite Koopman model.

\begin{theorem}[Identification of invariant observable dynamics]
\label{thm:invariant-identification}
Let $T$ be measure preserving and let $V\subset\mathcal H$ be finite-dimensional. Writing $A=K_V(T)$, we have
\[
W_V(T)=\bigoplus_{\lambda\in\sigma(A)\cap\mathbb T}\ker(A-\lambda I),
\qquad
K_T|_{W_V(T)}=A|_{W_V(T)}.
\]
In particular, if $S,T\in\operatorname{MP}(X,\mu)$ satisfy
\[
K_V(S)=K_V(T),
\]
then
\[
W_V(S)=W_V(T)=:W,
\qquad
K_S|_W=K_T|_W.
\]
In particular, the finite Koopman model $K_V(T)$ determines both the largest $K_T$-invariant subspace contained in $V$ and the action of $K_T$ on that subspace, throughout $\operatorname{MP}(X,\mu)$.
\end{theorem}

\begin{proof}
By Lemma~\ref{lem:peripheral-lifting}, each eigenspace $\ker(A-\lambda I)$ with $|\lambda|=1$ consists of Koopman eigenfunctions and is therefore contained in $W_V(T)$. This gives one inclusion. For the reverse inclusion, the restriction $K_T|_{W_V(T)}$ is an isometry on a finite-dimensional invariant subspace. It is therefore unitary and admits an orthonormal basis of eigenfunctions with eigenvalues on the unit circle. Each such eigenfunction belongs to $V$, so Lemma~\ref{lem:peripheral-lifting} identifies it with an eigenfunction of $A$.  Since these eigenfunctions form a basis for $W_V(T)$, the entire subspace is contained in the stated direct sum. This proves the reverse inclusion.

Moreover, for every $f\in W_V(T)$, the invariance of $W_V(T)$ implies that $K_Tf\in W_V(T)\subseteq V$. Since $P_V$ acts as the identity on $V$, we have
\[
Af=P_VK_Tf=K_Tf.
\]
Thus, $K_T$ and $A$ agree on $W_V(T)$.

If $K_V(S)=K_V(T)=A$, the formula
\[
W_V(T)=\bigoplus_{\lambda\in\sigma(A)\cap\mathbb T}\ker(A-\lambda I)
\]
gives $W_V(S)=W_V(T)$. Since both Koopman operators agree with $A$ on this common subspace, their restrictions are equal.

\end{proof}

We note that the theorem concerns the invariant subspace contained in $V$. The full Koopman operator may have additional eigenfunctions outside $V$, and the finite model need not identify those eigenfunctions or the dynamics they generate.

\subsection{Consequences for dynamical properties}

The preceding theorem shows that the finite Koopman model determines the invariant part of $V$ and the action of the Koopman operator on that subspace. This  yields conclusions about dynamical properties at particular transformations. As recalled in Section~2.3, nonconstant Koopman eigenfunctions can establish that a system is not ergodic or not weakly mixing.

\begin{corollary}[Finite certificates for failure of ergodicity and weak mixing]
\label{cor:ergodicity-mixing}
Let $T\in\operatorname{MP}(X,\mu)$, let $V\subset\mathcal H$ be finite-dimensional, and write $A=K_V(T)$.

\begin{enumerate}
\item If $\ker(A-I)$ contains a nonconstant observable, then $T$ is non-ergodic. Moreover, every $S\in\operatorname{MP}(X,\mu)$ satisfying $K_V(S)=A$ is also non-ergodic.

\item If $A$ has a nonconstant eigenfunction with an eigenvalue $\lambda\in\mathbb T$, then $T$ is not weakly mixing. Moreover, every $S\in\operatorname{MP}(X,\mu)$ satisfying $K_V(S)=A$ also fails to be weakly mixing.
\end{enumerate}

Thus, in the respective cases, the finite model identifies non-ergodicity or failure of weak mixing at $T$.
\end{corollary}

\begin{proof}
Let $S\in\operatorname{MP}(X,\mu)$ satisfy $K_V(S)=A$. By Lemma~\ref{lem:peripheral-lifting}, every eigenfunction of $A$ with eigenvalue in $\mathbb T$ is also an eigenfunction of $K_S$ with the same eigenvalue. In particular, a nonconstant $f\in\ker(A-I)$ satisfies $K_Sf=f$, so $S$ is not ergodic. More generally, any nonconstant eigenfunction of $A$ with eigenvalue in $\mathbb T$ rules out weak mixing of $S$. Since these conclusions hold for every compatible $S$, the corresponding properties are identified at $T$ by $V$.
\end{proof}

These conditions provide sufficient certificates for the failure of ergodicity and weak mixing, not necessary conditions. If no nonconstant eigenfunction is detected in $V$, the transformation may still have such eigenfunctions outside $V$. Thus, the absence of these certificates does not establish ergodicity or weak mixing.

In some cases, the identified observables contain enough information to determine the underlying transformation itself. This is the situation in the rotation example of Section~2.4, where the observable $z$ distinguishes points on the circle.  The essential ingredients of that example are recorded int he following. 

\begin{corollary}[Identification of the transformation]
\label{cor:identify-transformation}
Let $T\in\operatorname{MP}(X,\mu)$, and let $f_1,\ldots,f_m$ be a basis for $W_V(T)$. Suppose that the map
\[
\Phi:X\longrightarrow\mathbb C^m,
\qquad
\Phi(x)=(f_1(x),\ldots,f_m(x)),
\]
is injective on a measurable set of full measure. Then every $S\in\operatorname{MP}(X,\mu)$ satisfying $K_V(S)=K_V(T)$ agrees with $T$ almost everywhere. Consequently, $V$ identifies at $T$ every dynamical quantity that is invariant under almost-everywhere equality of transformations.
\end{corollary}

\begin{proof}
Let $S\in\operatorname{MP}(X,\mu)$ satisfy $K_V(S)=K_V(T)$. By Theorem~\ref{thm:invariant-identification}, we have $K_S|_W=K_T|_W$, where $W=W_V(T)=W_V(S)$. Since each $f_j\in W$, it follows that
\[
K_Sf_j=K_Tf_j,
\]
or equivalently,
\[
f_j(S(x))=f_j(T(x))
\qquad\text{for almost every }x\in X.
\]
Since $\Phi$ is defined by these finitely many observables, we obtain
\[
\Phi(S(x))=\Phi(T(x))
\qquad\text{for almost every }x\in X.
\]

By assumption, there exists a measurable set $X_0\subseteq X$ with $\mu(X_0)=1$ on which $\Phi$ is injective. Since $S$ and $T$ preserve $\mu$,
\[
\mu(S^{-1}(X_0))=\mu(T^{-1}(X_0))=1.
\]
Thus, for almost every $x\in X$, both $S(x) \in X_0$ and $T(x) \in X_0$. The injectivity of $\Phi$ then implies $S(x)=T(x)$ almost everywhere.
\end{proof}

The assumption in this corollary is stronger than that of Theorem~\ref{thm:invariant-identification}. In general, the observables in $W_V(T)$ need not distinguish states, even though their evolution is identified exactly. In that case they may still describe a common factor of the dynamics.

\subsection{Identification of compact rotation factors}


Theorem 3.2 shows that the finite Koopman model
determines $W_V(T)$ and the action of the Koopman operator on this subspace. When $T$ is ergodic, the nonzero eigenfunctions in $W_V(T)$ can be normalized to take values in $\mathbb T$, and hence provide rotation coordinates. However, these coordinates need not be independent. For example, if $K_Tf=\lambda f$ with $|f|=1$ almost everywhere, then $K_T(f^2)=\lambda^2 f^2$, and the joint observable $(f,f^2)$ takes values in
\[
\{(z,z^2):z\in\mathbb T\}\subsetneq\mathbb T^2.
\]
Thus, several eigenfunctions need not generate a rotation on the full torus.

We now identify the compact rotation factor generated by the eigenfunctions in $W_V(T)$.  In addition to determining the rotation system, we show that the associated factor map is shared by every measure-preserving transformation with the same finite Koopman model.

\begin{theorem}[Identification of a common rotation factor]
\label{thm:common-rotation}
Let $T\in\operatorname{MP}(X,\mu)$ be ergodic, let $V\subset\mathcal H$ be finite-dimensional, and suppose that $W=W_V(T)\neq\{0\}$. Then the observables in $W$ generate a compact rotation factor $(G,m_G,R_a)$ of $T$, with factor map $\pi:X\to G$.

Moreover, every $S\in\operatorname{MP}(X,\mu)$ satisfying $K_V(S)=K_V(T)$ also satisfies
\[
\pi\circ S=R_a\circ\pi.
\]
In particular, the finite Koopman model identifies a common rotation factor with the same factor map for every compatible transformation $S$. No ergodicity assumption is required on $S$.

\end{theorem}

\begin{proof}
Write $A=K_V(T)$. By
Theorem~\ref{thm:invariant-identification},
the restriction $K_T|_W=A|_W$ is unitary.
Choose an orthonormal basis $f_1,\ldots,f_m$
of $W$ satisfying
\[
K_Tf_j=Af_j=\lambda_jf_j,
\qquad |\lambda_j|=1.
\]
Set $a=(\lambda_1,\ldots,\lambda_m)\in\mathbb T^m$
and let
\[
G=\overline{\{a^n:n\in\mathbb Z\}}
\subseteq\mathbb T^m.
\]
Let $R_a$ denote coordinatewise multiplication
by $a$ on $\mathbb T^m$ and its restriction to $G$.

Since $|f_j|$ is $T$-invariant and $T$ is
ergodic, $|f_j|$ is constant almost everywhere.
The normalization $\|f_j\|=1$ implies that
$|f_j|=1$ almost everywhere. We may therefore
define
\[
F:X\longrightarrow\mathbb T^m,
\qquad
F(x)=(f_1(x),\ldots,f_m(x)).
\]
The eigenfunction identities imply
\[
\begin{aligned}
F(T(x))
&=(f_1(T(x)),\ldots,f_m(T(x)))\\
&=(\lambda_1f_1(x),\ldots,\lambda_mf_m(x))\\
&=R_a(F(x))
\end{aligned}
\]
Thus, $F\circ T=R_a\circ F$ almost everywhere.
Since $T$ preserves $\mu$, the pushforward measure
$\nu=F_*\mu$ is invariant under $R_a$ on
$\mathbb T^m$. Moreover, the preimage under $F$
of any $R_a$-invariant set is $T$-invariant.
Ergodicity of $T$ therefore implies that
$\nu$ is ergodic under $R_a$.

We next identify the measure $\nu$. Recall that
$G=\overline{\{a^n:n\in\mathbb Z\}}$. Let
\[
q:\mathbb T^m\longrightarrow\mathbb T^m/G
\]
denote the quotient map. Since $a\in G$, we have
$q\circ R_a=q$. Consequently, $q_*\nu$ is
ergodic under the identity transformation on
$\mathbb T^m/G$. The only ergodic probability
measures for the identity transformation are
point masses. Thus, for some $b\in\mathbb T^m$,
\[
q_*\nu=\delta_{bG},
\]
which means that $\nu$ is supported on the
coset $bG$.

Since $\nu$ is invariant under $R_a$, it is
invariant under translation by every power of
$a$. As these powers are dense in $G$, continuity
of translations implies that $\nu$ is invariant
under translation by every element of $G$.
Translating $\nu$ by $b^{-1}$ therefore gives
a translation-invariant probability measure
on $G$. By uniqueness of normalized Haar measure,
this measure is $m_G$.

Define
\[
\pi:X\longrightarrow G,\qquad
\pi(x)=b^{-1}F(x),
\]
where the map may be defined arbitrarily on a
null set. By construction,
\[
\pi_*\mu=m_G.
\]
Moreover, since $\mathbb T^m$ is abelian,
\[
\pi(T(x))
=b^{-1}aF(x)
=a\pi(x)
=R_a(\pi(x))
\]
almost everywhere. Hence
\[
\pi\circ T=R_a\circ\pi.
\]
This proves that $(G,m_G,R_a)$ is a compact
rotation factor of $T$. Since the coordinates
of $\pi$ are constant multiples of the basis
functions $f_1,\ldots,f_m$, this factor is
generated by the observables in $W$.



Now let $S\in\operatorname{MP}(X,\mu)$ satisfy
$K_V(S)=K_V(T)$. By
Theorem~\ref{thm:invariant-identification},
we have $K_S|_W=K_T|_W$, so
\[
K_Sf_j=K_Tf_j=\lambda_jf_j
\]
for every $j=1,\ldots,m$. Hence
$F\circ S=R_a\circ F$, and consequently
\[
\pi\circ S=R_a\circ\pi
\]
almost everywhere. Therefore, the same
compact rotation factor, with the same
factor map $\pi$, is shared by every
transformation compatible with $T$.
\end{proof}

The factor generated by $W_V(T)$ is intrinsic to
this subspace. Indeed, the coordinates of $\pi$
are nonzero constant multiples of a basis of
$W_V(T)$, so the sigma-algebra generated by
$\pi$ is precisely the sigma-algebra generated
by the observables in $W_V(T)$, modulo null sets.
Although the coordinate representation depends
on the choice of eigenbasis and the normalization
of its eigenfunctions, the resulting factor
is determined up to isomorphism. Once these
coordinates are fixed, the same factor map
$\pi$ applies to every compatible transformation.

If $W_V(T)$ contains no nonconstant observables, the factor is the trivial one-point system. Otherwise, it is nontrivial, but need not be the full rotation factor generated by all Koopman eigenfunctions of $T$. Thus, the finite model identifies the rotation dynamics generated by the eigenfunctions contained in $V$, but need not identify the remaining dynamics of the system.

Every compact rotation factor identified above has zero Kolmogorov--Sinai entropy. Indeed, rotations are isometries with respect to a translation-invariant metric, and therefore have zero topological entropy. Their measure-theoretic entropy is consequently zero~\cite{Walters1982,VianaOliveira2016}. However, although the entropy of a factor is bounded above by that of the full system, the two need not be equal~\cite{Walters1982}. Thus, identifying a compact rotation factor does not, in general, determine the entropy of the underlying transformation.  The next section examines how much Kolmogorov--Sinai entropy can be determined from a prescribed finite Koopman model.

\section{Entropy ambiguity from finite Koopman models}
\label{sec:entropy-ambiguity}

Section~3 shows that a finite Koopman model can identify invariant
observable dynamics and, under ergodicity, the compact rotation factor
generated by those observables. Such a factor need not describe the full
system. We now consider whether a finite model can determine the
Kolmogorov--Sinai entropy of the underlying transformation. We show
that, for every prescribed finite-dimensional observable space, a
single compression is realized by automorphisms of every finite
nonnegative entropy. Thus entropy is not identified throughout the class
of finite-entropy automorphisms, even when the compression is known
exactly. In Section 5, we consider a restricted geometric class
on which entropy can instead be identified.

Throughout this section, let
\[
    X=[0,1)^2, \qquad \mu=\text{Lebesgue measure},
\]
and write $\mathcal H=L^2(X,\mu)$.

\subsection{Entropy and the admissible class}
\label{subsec:entropy-class}

Recall the definition of $h_\mu(T)$ from Section~2.3. We use several
standard facts about measure-theoretic entropy. Entropy is invariant
under measure-preserving isomorphism, and it is additive under products.
In particular, if $R$ preserves a probability measure $\nu$ on $Y$
and $\operatorname{id}_Z$ is the identity on a probability space
$(Z,\zeta)$, then
\begin{equation}
    h_{\zeta\otimes\nu}(\operatorname{id}_Z\times R) = h_\zeta(\operatorname{id}_Z) + h_\nu(R)
    =h_\nu(R).
    \label{eq:entropy-identity-product}
\end{equation}
For a two-sided Bernoulli shift with symbol probabilities
$p_1,\ldots,p_s$, its entropy is
\[
    -\sum_{k=1}^s p_k\log p_k.
\]
Allowing the number of symbols to vary gives a Bernoulli shift of any
prescribed positive finite entropy. These facts are classical; see
\cite{Walters1982,VianaOliveira2016}.

Entropy is not a spectral invariant of the Koopman operator, meaning that it is not preserved under unitary equivalence of the induced Koopman operators on $\mathcal H$.  Indeed, nontrivial finite-alphabet Bernoulli shifts have countable Lebesgue spectrum on the orthogonal complement of the constants, regardless of their entropy~\cite{VianaOliveira2016}. Related examples in diffraction theory exhibit different entropy values despite identical two-point autocorrelations~\cite{BaakeGrimm2009}. The question considered here is different, since we fix the probability space and the observable space and require exact equality of the resulting compression operators.

For the negative result we take as our admissible class the automorphisms of finite entropy
\[
    \mathcal C_{\mathrm{fin}}
    :=\{T\in\operatorname{Aut}(X,\mu):h_\mu(T)<\infty\}.
\]
No ergodicity assumption is imposed. Identification of entropy
throughout $\mathcal C_{\mathrm{fin}}$ would mean that for every
$S,T\in\mathcal C_{\mathrm{fin}}$,
\[
    K_V(S)=K_V(T) \quad\Longrightarrow\quad
    h_\mu(S)=h_\mu(T).
\]
We will show that this implication fails for every finite-dimensional
$V\subset\mathcal H$. More strongly, a single finite model can be
compatible with every possible finite entropy value.

\subsection{Technical Tools and Lemmas}
\label{subsec:entropy-tools}


We begin by establishing the tools needed for the negative result. These consist of a density theorem for measure-preserving automorphisms and two lemmas that allow us to obtain exact finite-dimensional identities from this density.

Let $(Y,\nu)=([0,1),\text{Lebesgue measure})$. An automorphism
$R\in\operatorname{Aut}(Y,\nu)$ is \emph{aperiodic} if
\[
    \nu\bigl(\{y:R^n y=y\}\bigr)=0
    \qquad\text{for every }n\geq1.
\]
Two automorphisms are \emph{conjugate} if one has the form $C^{-1}RC$ for some
$C\in\operatorname{Aut}(Y,\nu)$. We equip
$\operatorname{Aut}(Y,\nu)$ with its weak topology, in which
$R_n\to R$ means (see~\cite[Chapter~1]{Kechris2010})
\[
    \nu(R_n^{-1}A\,\triangle\,R^{-1}A)\longrightarrow0
    \qquad\text{for every measurable }A\subseteq Y.
\]
Equivalently, $K_{R_n}\to K_R$ strongly on $L^2(Y,\nu)$ \footnote{The strong convergence follows from the fact that the weak topology convergence gives strong convergence on  indicator functions; the rest follows for all $L^2$ observables by approximation.}.

\begin{theorem}[Halmos's conjugacy lemma]
\label{thm:halmos-conjugacy}
If $R\in\operatorname{Aut}(Y,\nu)$ is aperiodic, then its conjugacy
class
\[
    \mathcal O(R)
    :=\{C^{-1}RC:C\in\operatorname{Aut}(Y,\nu)\}
\]
is dense in $\operatorname{Aut}(Y,\nu)$ for the weak topology.
\end{theorem}

We use this classical result in the form stated in~\cite[Theorem~2.4]{Kechris2010}. The following lemma uses finite-dimensional
convexity to obtain exact representations from dense subsets.
Recall that the affine hull $\operatorname{aff}(C)$ of a set
$C$ is the smallest affine subspace containing $C$. The
relative interior $\operatorname{ri}(C)$ consists of those
points in $C$ that are interior relative to
$\operatorname{aff}(C)$. In particular, a nonempty convex
set in a finite-dimensional space has nonempty relative
interior, even if its ordinary interior is empty~\cite[Theorem~6.2]{Rockafellar1970}.

\begin{lemma}[Dense images and relative interiors]
\label{lem:dense-convex}
Let $G$ be a nonempty topological space, let $E$ be a finite-dimensional
real vector space, and let $F:G\to E$ be continuous. If $D\subseteq G$
is dense, then
\[
    \operatorname{ri}\bigl(\operatorname{conv}F(G)\bigr)
    \subseteq \operatorname{conv}F(D).
\]
Here $\operatorname{conv}$ denotes the set of finite convex
combinations, without taking its closure. Consequently, if
$\{D_\alpha\}_{\alpha\in I}$ is any family of dense subsets of $G$,
then
\[
    \operatorname{ri}\bigl(\operatorname{conv}F(G)\bigr)
    \subseteq
    \bigcap_{\alpha\in I}\operatorname{conv}F(D_\alpha).
\]
\end{lemma}

\begin{proof}
Set $C=\operatorname{conv}F(G)$ and
$C_D=\operatorname{conv}F(D)$. Since $D$ is dense and $F$ is
continuous, every point of $F(G)$ belongs to $\overline{F(D)}$.
Taking finite convex combinations gives
\[
    C_D\subseteq C\subseteq\overline{C_D},
\]
and hence $\overline{C_D}=\overline C$. In finite dimensions a
nonempty convex set has the same relative interior as its closure
\cite[Theorem~6.3]{Rockafellar1970}. Therefore
\[
    \operatorname{ri}(C)
    =\operatorname{ri}(\overline C)
    =\operatorname{ri}(\overline{C_D})
    =\operatorname{ri}(C_D)
    \subseteq C_D.
\]
The assertion for a family of dense sets follows by applying the
first conclusion to each $D_\alpha$.
\end{proof}

Thus, the same point in the relative interior can be represented
exactly as a finite convex combination of points from each dense
image. The point is fixed; the terms and coefficients may vary with the
dense subset. We will apply this to the dense conjugacy classes of
automorphisms having different entropies.

The next lemma allows us to realize convex combinations of
finite compressions by a single transformation. It provides
a measurable partition on which finitely many integrals
are simultaneously divided in prescribed proportions.

\begin{lemma}[Simultaneous proportional splitting]
\label{lem:proportional-splitting}
Let $(Z,\zeta)$ be a nonatomic probability space, let
$g_1,\ldots,g_m\in L^1(Z,\zeta;\mathbb R)$, and let
$p_1,\ldots,p_q\geq0$ satisfy $\sum_{k=1}^q p_k=1$. There is a
measurable partition $Z=E_1\sqcup\cdots\sqcup E_q$, modulo null sets,
such that for every $1\leq k\leq q$ and $1\leq j\leq m$,
\[
    \zeta(E_k)=p_k,
    \qquad
    \int_{E_k}g_j\,d\zeta
    =p_k\int_Zg_j\,d\zeta.
\]
\end{lemma}

\begin{proof}
Define the finite-dimensional vector measure
\[
    \Lambda(E)
    =\left(\zeta(E),\int_E g_1\,d\zeta,\ldots,
                    \int_E g_m\,d\zeta\right).
\]
Each coordinate of $\Lambda$ is absolutely continuous
with respect to the nonatomic measure $\zeta$.
Lyapunov's convexity theorem states that the range of
a finite-dimensional nonatomic vector measure is compact
and convex~\cite{DiestelUhl1977,DaiFeinberg2014}. This also holds for
its restriction to any measurable subset of $Z$.

Since $0$ and $\Lambda(Z)$ belong to the range, so does
$p_1\Lambda(Z)$. Choose $E_1$ with
$\Lambda(E_1)=p_1\Lambda(Z)$. Its complement has vector measure
$(1-p_1)\Lambda(Z)$. If $p_1<1$, apply the same argument to the
restriction of $\Lambda$ to this complement with proportion
$p_2/(1-p_1)$. Continuing in this way produces disjoint sets $E_k$
with $\Lambda(E_k)=p_k\Lambda(Z)$. Zero weights are assigned empty
sets, and a final weight exhausting the remaining mass is assigned
the remaining set. The coordinates of $\Lambda$ give the stated
identities.
\end{proof}

We now have the ingredients for the negative result.
Halmos's conjugacy lemma provides dense classes of automorphisms
with prescribed entropy. The convexity lemma allows us to find
a common finite-dimensional compression matrix expressed as
an exact convex combination over each of these classes.
Finally, the splitting lemma allows us to realize these
combinations as the compression of a single measure-preserving
automorphism.

\subsection{Universal entropy ambiguity}
\label{subsec:universal-entropy}

\begin{theorem}[Entropy ambiguity]
\label{thm:universal-entropy-ambiguity}
For every finite-dimensional $V\subset L^2(X,\mu)$, there exists an
operator $M_V:V\to V$ such that for every $h\in[0,\infty)$ there is a
measure-preserving automorphism $T_h\in\mathcal C_{\mathrm{fin}}$
satisfying
\[
    K_V(T_h)=M_V,
    \qquad
    h_\mu(T_h)=h.
\]
Consequently, no finite-dimensional observable space identifies
entropy throughout $\mathcal C_{\mathrm{fin}}$. The same conclusion
holds for the class of automorphisms with entropy in $[0,H]$, for every
fixed $H>0$.
\end{theorem}

\begin{proof}
Write $X=Z\times Y$, where both factors are $[0,1)$ with Lebesgue
measures $\zeta$ and $\nu$. Fix an orthonormal basis
$f_1,\ldots,f_N$ of $V$. The case $V=\{0\}$ is immediate, so assume the dimension
$N\geq1$.

\emph{A continuous finite record.}
For $R\in\operatorname{Aut}(Y,\nu)$, define
\[
    F_V(R)=K_V(\operatorname{id}_Z\times R):V\longrightarrow V.
\]
In the prescribed orthonormal basis, the entries of this operator are
\begin{equation}
    [F_V(R)]_{ij}
    =\int_Z\int_Y
      f_j(z,Ry)\overline{f_i(z,y)}\,d\nu(y)\,d\zeta(z).
    \label{eq:entropy-finite-record}
\end{equation}
We regard $\operatorname{End}(V)$ as a finite-dimensional real vector
space, by taking real and imaginary parts of these entries.

The map $F_V$ is continuous for the weak topology on automorphisms.
Indeed, if $R_n\to R$ weakly, then $K_{R_n}\to K_R$ strongly on
$L^2(Y,\nu)$. For $f(z,y)=u(z)v(y)$,
\[
\begin{aligned}
&\|f\circ(\operatorname{id}_Z\times R_n)
       -f\circ(\operatorname{id}_Z\times R)\|_{L^2(X)}\\
&\hspace{1.5cm}
  =\|u\|_{L^2(Z)}\|K_{R_n}v-K_Rv\|_{L^2(Y)}\longrightarrow0.
\end{aligned}
\]
Finite sums of product functions are dense in $L^2(X,\mu)$, and all
these Koopman operators have norm one. It follows that the convergence
holds for every $f\in L^2(X,\mu)$, and therefore the matrix entries
in \eqref{eq:entropy-finite-record} depend continuously on $R$.
No restriction on the coordinate dependence of the observables $f_i$
is used here.

\emph{A common compression for all entropies.}
Let
\[
    \mathcal A_V
    :=\operatorname{conv}
      \{F_V(R):R\in\operatorname{Aut}(Y,\nu)\}.
\]
Choose and fix any $M\in\operatorname{ri}(\mathcal A_V)$; this
relative interior is nonempty because $\mathcal A_V$ is a nonempty
convex set in a finite-dimensional space. The choice of $M$ is made
before the entropy value $h$ is specified.

For each $h\geq0$, choose an aperiodic automorphism $R_h$ of $Y$
with $h_\nu(R_h)=h$. For $h=0$, one may use an irrational rotation.
For $h>0$, take a two-sided finite-alphabet Bernoulli shift with
entropy $h$ and represent it on $Y$ by a measure-space isomorphism, using the isomorphism theorem for nonatomic standard probability spaces~\cite{VianaOliveira2016}.
By Halmos's conjugacy lemma, $\mathcal O(R_h)$ is dense in
$\operatorname{Aut}(Y,\nu)$. Lemma~\ref{lem:dense-convex} therefore
gives
\[
    M\in\operatorname{conv}F_V(\mathcal O(R_h)).
\]
Hence, for each $h$, there are automorphisms
$A_k=C_k^{-1}R_hC_k$ and positive coefficients $p_k$ such that
\begin{equation}
    M=\sum_{k=1}^q p_kF_V(A_k),
    \qquad \sum_{k=1}^q p_k=1.
    \label{eq:entropy-common-combination}
\end{equation}
The number $q$, the automorphisms $A_k$, and the coefficients $p_k$
may depend on $h$, but the operator $M$ does not. The equality in
\eqref{eq:entropy-common-combination} is exact.

\emph{Realization by a deterministic automorphism.}
Fix $h$ and a representation
\eqref{eq:entropy-common-combination}. For $1\leq i,j\leq N$ and
$1\leq k\leq q$, define
\[
    g_{ij,k}(z)
      :=\int_Y f_j(z,A_ky)\overline{f_i(z,y)}\,d\nu(y).
\]
By Cauchy--Schwarz and invariance of $\nu$,
\[
    \int_Z|g_{ij,k}(z)|\,d\zeta(z)
    \leq \|f_j\|_{L^2(X)}\|f_i\|_{L^2(X)}=1,
\]
so each $g_{ij,k}$ belongs to $L^1(Z,\zeta)$.
Apply Lemma~\ref{lem:proportional-splitting} to the real and
imaginary parts of all these functions, with weights
$p_1,\ldots,p_q$. We obtain a partition
$Z=E_1\sqcup\cdots\sqcup E_q$ satisfying
\[
    \zeta(E_k)=p_k,
    \qquad
    \int_{E_k}g_{ij,\ell}\,d\zeta
    =p_k\int_Zg_{ij,\ell}\,d\zeta
\]
for all $i,j,k,\ell$.

Define
\begin{equation}
    T_h(z,y)=(z,A_k y),\qquad z\in E_k.
    \label{eq:entropy-piecewise-map}
\end{equation}
Since the $E_k\times Y$ are invariant and each $A_k$ is a
measure-preserving automorphism, so is $T_h$. Moreover,
\[
\begin{aligned}
    \langle K_{T_h}f_j,f_i\rangle
      &=\sum_{k=1}^q\int_{E_k}g_{ij,k}\,d\zeta\\
      &=\sum_{k=1}^q p_k\int_Zg_{ij,k}\,d\zeta\\
      &=\sum_{k=1}^q p_k[F_V(A_k)]_{ij}=M_{ij}.
\end{aligned}
\]
Thus $K_V(T_h)=M$.

\emph{Entropy of the realization.}
On $E_k\times Y$, define
$\Phi(z,y)=(z,C_k y)$. This piecewise definition gives a
measure-preserving automorphism of $X$. Since
$A_k=C_k^{-1}R_hC_k$,
\[
    \Phi T_h\Phi^{-1}=\operatorname{id}_Z\times R_h.
\]
Entropy invariance under isomorphism and
\eqref{eq:entropy-identity-product} give
\[
    h_\mu(T_h)
    =h_{\zeta\otimes\nu}(\operatorname{id}_Z\times R_h)
    =h_\nu(R_h)=h.
\]
The operator $M$ is fixed independently of $h$, so taking $M_V=M$
proves the first assertion. Restricting the construction to
$h\in[0,H]$ proves the entropy-bounded assertion.
\end{proof}

The proof gives more than the existence of a single ambiguous finite
model. The initial choice of $M$ was arbitrary in a relative-interior
set, and the subsequent construction applies to every such choice.
We record this as a separate consequence.

\begin{corollary}[A family of entropy-ambiguous models]
\label{cor:relative-interior-entropy}
Fix a finite-dimensional $V\subset L^2(X,\mu)$ and let
\[
    \mathcal A_V
      =\operatorname{conv}
        \{K_V(\operatorname{id}_Z\times R):
                  R\in\operatorname{Aut}(Y,\nu)\}.
\]
For every $M\in\operatorname{ri}(\mathcal A_V)$,
\[
    \{h_\mu(T):T\in\mathcal C_{\mathrm{fin}},\ K_V(T)=M\}
      =[0,\infty).
\]
In particular, universal entropy ambiguity holds on a relatively
open and dense subset of $\mathcal A_V$.
\end{corollary}

\begin{proof}
The proof of Theorem~\ref{thm:universal-entropy-ambiguity}
constructs $T_h$ for every choice
$M\in\operatorname{ri}(\mathcal A_V)$. The final assertion follows
because the relative interior of a nonempty finite-dimensional
convex set is relatively open and dense in that set~\cite{Rockafellar1970}.
\end{proof}

The set $\mathcal A_V$ was defined as a convex hull of finite
Koopman models, so its elements initially represent convex
combinations of compressions rather than necessarily the
compression of a single transformation. The splitting argument
shows that every element of $\mathcal A_V$ is, in fact,
realizable as the compression of a measure-preserving
automorphism. Moreover, the corollary establishes that every
model in $\operatorname{ri}(\mathcal A_V)$ is compatible with
every finite nonnegative entropy value.

The scope of this conclusion depends on the size of $\mathcal A_V$. Its relative interior is taken within its affine hull, and $\mathcal A_V$ may be a lower-dimensional
subset of $\operatorname{End}(V)$, or even a single point.
Consequently, the corollary does not establish that entropy
ambiguity is generic among all finite models realized by
$\mathcal C_{\mathrm{fin}}$. There is also a restriction on
the transformations produced by the construction: each
preserves the first coordinate and is therefore nonergodic.
Thus, the result does not establish entropy ambiguity
within more restricted classes, such as ergodic, mixing,
or smooth automorphisms.

The preceding result concerns the compression of the Koopman
operator after a single iteration. One might hope that
retaining information from additional iterates would resolve
the entropy ambiguity. Such correlations are, for example, used to approximate spectral measures of the Koopman operator~\cite{KordaPutinarMezic2020,ColbrookTownsend2024}. The following corollary shows that
this is not the case when only finitely many iterates are
considered.

\begin{corollary}[Finitely many exact lagged compressions]
\label{cor:lagged-entropy}
Let $V\subset L^2(X,\mu)$ be finite dimensional and let
$\mathcal L\subset\mathbb Z$ be finite. There exist operators
$M_\ell:V\to V$, $\ell\in\mathcal L$, such that for every
$h\in[0,\infty)$ there is $T_h\in\mathcal C_{\mathrm{fin}}$
satisfying
\[
    P_VK_{T_h}^{\ell}|_V=M_\ell
    \qquad (\ell\in\mathcal L),
    \qquad
    h_\mu(T_h)=h.
\]
\end{corollary}

\begin{proof}
The proof follows the same argument as
Theorem~\ref{thm:universal-entropy-ambiguity}.
For a finite set of lags $\mathcal L\subset\mathbb Z$,
replace $F_V$ by the map
\[
F_{V,\mathcal L}(R)
:=
\bigl(F_V(R^\ell)\bigr)_{\ell\in\mathcal L}.
\]
This map takes values in the finite-dimensional space
$\operatorname{End}(V)^{\mathcal L}$ and is continuous,
since $R\mapsto R^\ell$ is continuous in the weak
topology on automorphisms for each fixed integer $\ell$~\cite[Chapter~1]{Kechris2010}.

The convexity argument therefore gives a common tuple
of lagged compressions for automorphisms of every finite
entropy. Applying the proportional splitting lemma to
the integrands associated with all $\ell\in\mathcal L$
simultaneously gives a single transformation $T_h$.
Since the partition used in the construction is
invariant under $T_h$, its iterates satisfy
\[
T_h^\ell(z,y)=(z,A_k^\ell y),
\qquad z\in E_k.
\]
Consequently, the compression identities hold at
every lag in $\mathcal L$. The entropy calculation
is unchanged.
\end{proof}

Theorem~\ref{thm:universal-entropy-ambiguity} and
Corollary~\ref{cor:lagged-entropy} show that finitely many exact
correlations cannot identify entropy throughout
$\mathcal C_{\mathrm{fin}}$, regardless of the prescribed observable
space. The conclusion depends on allowing the broad class of
measure-preserving automorphisms, however. In Section~5 we restrict
the geometry of the transformations and show that a fixed polynomial
space identifies the entropy of generalized affine baker maps.

\section{Entropy identification on baker maps}
\label{sec:baker-entropy}

Section~4 shows that no prescribed finite-dimensional observable space
identifies entropy throughout the class of finite-entropy automorphisms
of the square. We now consider a restricted class for which entropy is
identified by a fixed finite Koopman model. The transformations are
generalized affine baker maps with a bounded number of branches. Their
piecewise affine structure allows a polynomial compression to determine
the branch widths, and hence the entropy, without requiring the
observable space to be Koopman invariant. Throughout this section, we let $X=[0,1)^2$ come equipped with Lebesgue measure $\mu$.

\subsection{Generalized affine baker maps}

Baker transformations provide classical geometric realizations of symbolic processes; see, for example, the more general construction in~\cite{Bose1989}. We consider the following piecewise affine subclass.

\begin{definition}[Generalized affine baker maps]
\label{def:generalized-baker}
Fix an integer $r\geq 2$. Let $1\leq s\leq r$ and let
$\mathbf a=(a_1,\ldots,a_s)$ satisfy
\[
    a_k>0,\qquad \sum_{k=1}^s a_k=1.
\]
Define
\[
    b_k:=\sum_{\ell<k}a_\ell,
    \qquad I_k:=[b_k,b_k+a_k),
\]
and set
\[
    B_{\mathbf a}(x,y)
    :=\left(\frac{x-b_k}{a_k},\,b_k+a_k y\right),
    \qquad (x,y)\in I_k\times[0,1).
\]
Let $\mathcal B_r$ denote the class of all such transformations.
\end{definition}

\begin{figure}[h!]
 \centering
 \includegraphics[width=\textwidth]{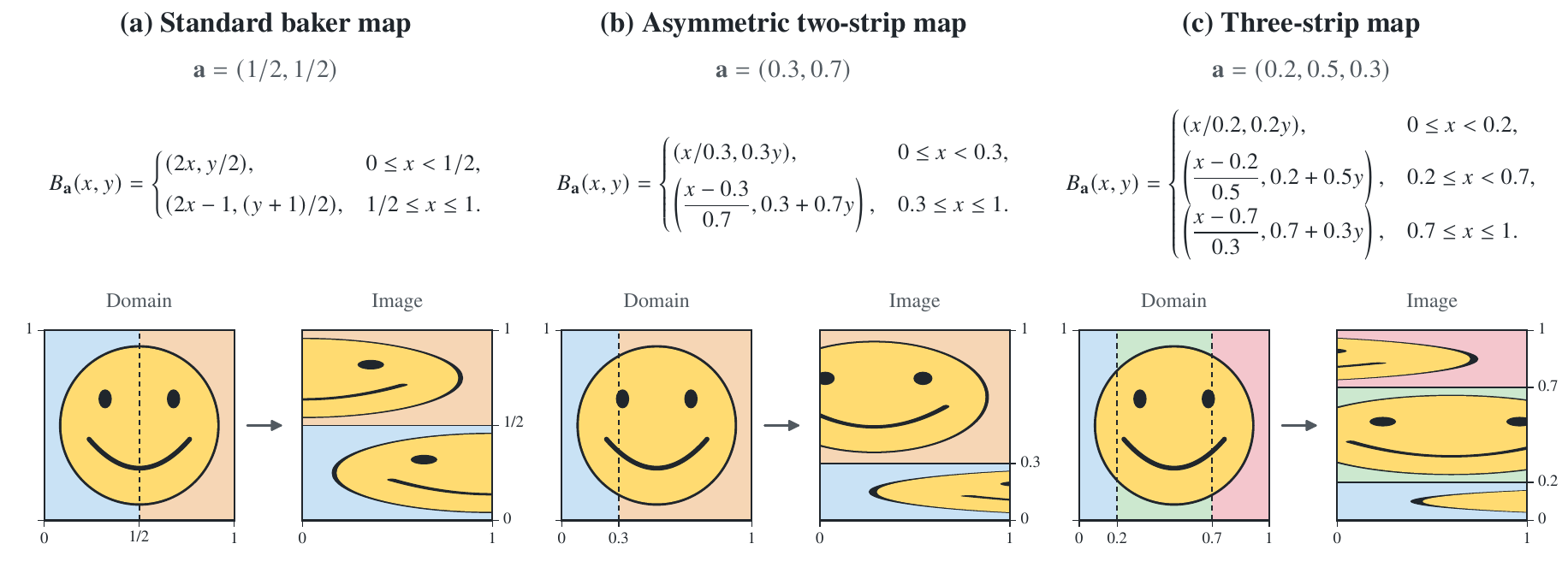}
 \caption{Examples of generalized affine baker maps with branch widths
$(1/2,1/2)$, $(0.3,0.7)$, and $(0.2,0.5,0.3)$. Each vertical strip
$I_k\times[0,1)$ is mapped affinely onto the horizontal strip
$[0,1)\times I_k$.}
 \label{fig:baker-maps}
\end{figure}

Each branch maps the vertical strip $I_k\times[0,1)$ onto the
horizontal strip $[0,1)\times I_k$. The map expands the first
coordinate by $1/a_k$ and contracts the second by $a_k$. The upper
bound $r$ is prescribed, but the number of branches $s$, their widths
$a_k$, and their boundaries $b_k$ are not. For $s=1$, the map is the
identity.  See Figure \ref{fig:baker-maps} for illustrations.

The Bernoulli representation of baker maps and the entropy formula for Bernoulli shifts are classical~\cite{Bose1989,Walters1982,VianaOliveira2016}. We give the calculation for the specific affine class used here.

\begin{proposition}[Entropy of generalized affine baker maps]
\label{prop:baker-entropy}
Every $B_{\mathbf a}\in\mathcal B_r$ is a measure-preserving
automorphism. If $s\geq2$, its two-sided branch itinerary gives a
measure-preserving isomorphism with the Bernoulli shift having symbol
probabilities $a_1,\ldots,a_s$. In particular, $B_{\mathbf a}$ is
mixing, and for every $s\geq1$,
\[
    h_\mu(B_{\mathbf a})=-\sum_{k=1}^s a_k\log a_k.
\]
\end{proposition}

\begin{proof}
On the branch $I_k\times[0,1)$, the image of $B_{\mathbf a}$ is
$[0,1)\times I_k$, with inverse
\[
    (x',y')\longmapsto
    \left(b_k+a_k x',\,\frac{y'-b_k}{a_k}\right).
\]
The branch images partition $X$ modulo boundaries, and the Jacobian
determinant on each branch is one. Thus $B_{\mathbf a}$ is a
measure-preserving automorphism.

Suppose $s\geq2$, and let
\[
    \mathcal P:=\{I_k\times[0,1):1\leq k\leq s\}.
\]
For $j\in\mathbb Z$, write $\kappa_j(x,y)=k$ when
$B_{\mathbf a}^j(x,y)\in I_k\times[0,1)$.  For each branch $k$, define
\[
    \tau_k:[0,1)\to I_k,\qquad
    \tau_k(u):=b_k+a_k u.
\]
This is the inverse of the first-coordinate map
$x\mapsto (x-b_k)/a_k$ on $I_k$.
Consequently, prescribing the first $n$ branch labels
$k_0,\ldots,k_{n-1}$ restricts the initial first
coordinate to the interval
\[
    \tau_{k_0}\circ\cdots\circ\tau_{k_{n-1}}([0,1)).
\]
So, for any $k_0,\ldots,k_{n-1}$,
\[
\begin{split}
    &\{(x,y):\kappa_j(x,y)=k_j,\ 0\leq j<n\}\\
    &\qquad=
    \bigl(\tau_{k_0}\circ\cdots\circ\tau_{k_{n-1}}([0,1))\bigr)
    \times[0,1)
\end{split}
\]
modulo boundaries. Since each $\tau_k$ contracts lengths by $a_k$,
this set has measure $\prod_{j=0}^{n-1}a_{k_j}$. Measure
preservation gives the same formula for consecutive labels beginning
at any integer time. Summing over unspecified labels then shows that
$(\kappa_j)_{j\in\mathbb Z}$ are independent with probabilities
$a_1,\ldots,a_s$.

We next show that the branch itinerary determines
the initial state $(x,y)$ almost everywhere.
Let $\rho=\max_k a_k<1$. Prescribing the first
$n$ future branch labels restricts $x$ to an
interval of length at most $\rho^n$.
Similarly, prescribing the first $n$ past branch
labels restricts $y$ to an interval of length
at most $\rho^n$, since the second coordinate
evolves according to
$y_{j+1}=\tau_{\kappa_j}(y_j)$.
Consequently, two points with the same
bi-infinite branch itinerary must agree in
both coordinates, since $\rho^n\to0$.
Thus the itinerary map is injective modulo
null sets and gives a measure-preserving
isomorphism with the corresponding two-sided
Bernoulli shift.
\end{proof}

\subsection{Entropy identification from polynomial compressions}

Fix the $r$-dimensional space
\[
    V_r:=\operatorname{span}\{1,x,\ldots,x^{r-1}\}
    \subset L^2(X,\mu),
\]
where $x$ denotes the first coordinate function on $X$. Let
$L_j$, $j\geq0$, be the real orthonormal polynomials on $[0,1]$
with $\deg L_j=j$ and positive leading coefficient. These are the
normalized shifted Legendre polynomials, with
\[
    L_0(x)=1,\qquad L_1(x)=\sqrt{12}\left(x-\frac12\right).
\]
Regarded as observables on $X$, the functions
$L_0,\ldots,L_{r-1}$ form an orthonormal basis of $V_r$.

\begin{theorem}[Entropy identification on the baker class]
\label{thm:baker-entropy-identification}
Let $r\geq2$, and let $B_{\mathbf a}\in\mathcal B_r$ have branch
widths $a_1,\ldots,a_s$, where $s\leq r$. The finite Koopman model
$K_{V_r}(B_{\mathbf a})$ is lower triangular in the basis
$(L_0,\ldots,L_{r-1})$, with diagonal entries
\[
    d_j=\sum_{k=1}^s a_k^{j+1},\qquad 0\leq j<r.
\]
Its spectrum, counted with algebraic multiplicity, determines the
multiset of branch widths $\{a_1,\ldots,a_s\}$ and consequently
$h_\mu(B_{\mathbf a})$. In particular, $V_r$ identifies entropy
throughout $\mathcal B_r$.
\end{theorem}

\begin{proof}
We first compute the matrix entries. Since $L_j$ depends only on the
first coordinate,
\[
\begin{split}
    \bigl[K_{V_r}(B_{\mathbf a})\bigr]_{ij}
    &=\langle K_{B_{\mathbf a}}L_j,L_i\rangle\\
    &=\sum_{k=1}^s\int_{b_k}^{b_k+a_k}
       L_j\left(\frac{x-b_k}{a_k}\right)L_i(x)\,dx\\
    &=\sum_{k=1}^s a_k\int_0^1
       L_j(u)L_i(b_k+a_k u)\,du.
\end{split}
\]
If $j>i$, then $L_i(b_k+a_k u)$ has degree $i<j$ and is
orthogonal to $L_j$. Thus the matrix is lower triangular.
For $i=j$, comparison of leading coefficients gives
\[
    L_j(b_k+a_k u)=a_k^jL_j(u)+Q_{j,k}(u),
    \qquad \deg Q_{j,k}<j,
\]
where $Q_{0,k}=0$. Orthogonality therefore yields
\[
    \int_0^1L_j(u)L_j(b_k+a_k u)\,du=a_k^j.
\]
This proves that the diagonal entries are $d_j=\sum_k a_k^{j+1}$.

Since the matrix is triangular, its eigenvalues are precisely these
entries, counted with algebraic multiplicity. If $s=1$, then
$B_{\mathbf a}$ is the identity, every $d_j=1$, and the only
positive branch width is $1$. If $s\geq2$, then $0<a_k<1$ for
all $k$, so
\[
    1=d_0>d_1>\cdots>d_{r-1}>0.
\]
Hence in either case the spectrum determines the ordered list
$d_0,\ldots,d_{r-1}$.

Pad $(a_1,\ldots,a_s)$ with zeros to obtain a list of length $r$,
and define its power sums
\[
    p_m:=\sum_{k=1}^r a_k^m=d_{m-1},
    \qquad 1\leq m\leq r.
\]
Let $e_0=1$ and let $e_j$ be the $j$th elementary symmetric sum of
this padded list. Newton's identities~\cite{Macdonald1995} give
\[
    j e_j=\sum_{m=1}^j(-1)^{m-1}e_{j-m}p_m,
    \qquad 1\leq j\leq r.
\]
Thus the known power sums determine $e_1,\ldots,e_r$ successively.
They determine the polynomial
\[
    Q(t):=t^r-e_1t^{r-1}+e_2t^{r-2}-\cdots+(-1)^re_r
         =\prod_{k=1}^r(t-a_k).
\]
Its roots, counted with multiplicity, are the padded branch widths.
Discarding the zero roots gives the multiset of positive branch
widths. Proposition~\ref{prop:baker-entropy} then determines
$h_\mu(B_{\mathbf a})$. Since this reconstruction depends only on
the finite Koopman model, entropy is identified throughout
$\mathcal B_r$.
\end{proof}

Polynomial spaces have previously been used in spectral
calculations for expanding interval maps
\cite{SlipantschukBandtlowJust2013,AkindjiEtAl2026}.
In particular, the relationship between polynomial
compressions and power sums of the branch widths has been
established for the two-branch setting
\cite{AkindjiEtAl2026}.
Here, we use this relationship to establish identification
of entropy on a class of baker maps for which neither the
number nor the widths of the branches are prescribed.

Theorem~\ref{thm:baker-entropy-identification} shows that
the geometric restrictions defining $\mathcal B_r$ allow
entropy to be recovered from a fixed finite Koopman model.
The compression records the first $r$ power sums of the
branch widths, which determine their multiset and hence
the entropy. Unlike the results of Section~3, this
identification does not rely on Koopman-invariant
observables. Indeed, for a nontrivial baker map, the
nonconstant compression eigenvalues lie strictly inside
the unit disk and do not belong to the spectrum of the
full Koopman operator on $L^2(X,\mu)$, since the latter is unitary~\cite{conway1990course}. Thus, these compression eigenvalues from $V_r$ are not eigenvalues of the full Koompan operator. Indeed, $V_r$ is not Koopman invariant for $s\geq2$.  To see this, note the observable
\[
    K_{B_{\mathbf a}}x=\frac{x-b_k}{a_k},\qquad x\in I_k,
\]
is piecewise affine with different expressions on the branches and
cannot agree almost everywhere with a global polynomial.

The conclusion depends, however, on the choice of
observable space. In particular, not every finite-dimensional
space of dimension $r$ identifies entropy on $\mathcal B_r$.
More strongly, there are arbitrarily large finite-dimensional
spaces that fail to identify entropy even on $\mathcal B_2$. 

To see this, consider the two baker maps
\[
    T=B_{(1/2,1/2)},\qquad
    S=B_{(1/3,2/3)}.
\]
Their entropies are different:
\[
    h_\mu(T)=\log 2,\qquad
    h_\mu(S)=H_b(1/3)<\log 2,
\]
where $H_b(t)=-t\log t-(1-t)\log(1-t)$.
Let
\[
    E=\left(\frac15,\frac14\right)\times[0,1).
\]
The first coordinate of $T(E)$ belongs to
$(2/5,1/2)$, while that of $S(E)$ belongs to
$(3/5,3/4)$. Consequently,
\[
    E\cap T(E)=E\cap S(E)=\varnothing.
\]

Fix $d\geq1$, and choose an orthonormal family
$f_1,\ldots,f_{d-1}$ of zero-mean observables
supported in $E$.  Define
\[
    W_d:=\operatorname{span}
    \{1,f_1,\ldots,f_{d-1}\}.
\]
For either $R=T$ or $R=S$, the support condition
implies
\[
    \langle K_Rf_j,f_i\rangle=0
\]
for all $i,j$. Moreover, the cross terms involving
the constant observable vanish by measure preservation
and the zero-mean assumption. Thus, in the prescribed
orthonormal basis,
\[
    K_{W_d}(T)=K_{W_d}(S)
    =
    \begin{pmatrix}
        1&0\\
        0&0_{d-1}
    \end{pmatrix}.
\]
Since $T$ and $S$ have different entropies, $W_d$
does not identify entropy throughout $\mathcal B_2$.

This example shows that increasing the dimension of
the observable space does not, by itself, guarantee
identification. The result of
Proposition~\ref{prop:identification-monotonicity}
provides a complementary conclusion: every
finite-dimensional space containing $V_r$ identifies
entropy throughout $\mathcal B_r$. Thus, while
identification is preserved under enlargement, the
observable space must first contain sufficient
information about the underlying dynamics.

\subsection{Choice and dimension of identifying observable spaces}
\label{subsec:baker-observable-spaces}

The preceding example shows that the dimension of an observable
space alone does not determine whether entropy can be identified.
Theorem~\ref{thm:baker-entropy-identification} provides one
identifying space, but does not establish that this particular
choice of observables, or even its dimension, is necessary.
We now consider alternative observable spaces and the smallest
dimension needed to identify entropy throughout $\mathcal B_r$.

Recall that the space
\[
    V_r=\operatorname{span}\{1,x,\ldots,x^{r-1}\}
\]
consists of polynomials in the first coordinate. An alternative
is to use the second coordinate. Let
\[
    U_r:=\operatorname{span}\{L_1(y),\ldots,L_{r-1}(y)\},
\]
where $L_j$ are the orthonormal polynomials introduced above. 
For comparison, the original space
$V_2=\operatorname{span}\{1,x\}$ gives the compression
\[
    [K_{V_2}(B_{\mathbf a})]
    =\begin{pmatrix}1&0\\0&\lambda\end{pmatrix}
\]
in the orthonormal basis $(L_0,L_1)$, where
$\lambda=\sum_{k=1}^s a_k^2$.
The one-dimensional space $U_2$, on the other hand, gives
$K_{U_2}(B_{\mathbf a})=\lambda I_{U_2}$.

Since each $L_j$, $j\geq1$, is orthogonal to constants, we have
$U_r\perp V_r$. Nevertheless, the compression
$K_{U_r}(B_{\mathbf a})$ also determines the branch widths.
Indeed, for $1\leq i,j<r$,
\[
    \langle K_{B_{\mathbf a}}L_j(y),L_i(y)\rangle
    =\sum_{k=1}^s a_k
      \int_0^1 L_j(b_k+a_k y)L_i(y)\,dy.
\]
The same polynomial orthogonality argument used in the proof of
Theorem~\ref{thm:baker-entropy-identification} shows that this
matrix is upper triangular, with diagonal entries
\[
    d_j=\sum_{k=1}^s a_k^{j+1},
    \qquad 1\leq j<r.
\]
Since $\sum_k a_k=1$ is already known, these entries supply all
the power sums required to recover the branch widths. Thus
$U_r$ identifies entropy throughout $\mathcal B_r$, despite
having dimension $r-1$ and being orthogonal to $V_r$.

In the two-branch case, the preceding construction
gives a one-dimensional identifying space. Indeed,
for $r=2$, we have
\[
    U_2=\operatorname{span}\{L_1(y)\}.
\]
The compression on this one-dimensional space is
multiplication by a scalar $\lambda$. By the
preceding calculation, this scalar is
\[
    \lambda=d_1=\sum_{k=1}^s a_k^2.
\]
For a two-branch map, the widths can be written
as $a_1=a$ and $a_2=1-a$, giving
\[
    \lambda=a^2+(1-a)^2.
\]
Solving for $a$ gives \(a=(1\pm\sqrt{2\lambda-1})/2\).  These two solutions merely exchange the branch widths $a$ verus $1-a$.  So without loss of generality,
\[
    \{a,1-a\}
    =
    \left\{
    \frac{1-\sqrt{2\lambda-1}}{2},
    \frac{1+\sqrt{2\lambda-1}}{2}
    \right\}.
\]
Thus, the compression determines the branch widths,
and hence the entropy. The one-branch identity is
also distinguished by $\lambda=1$, so $U_2$
identifies entropy throughout $\mathcal B_2$.

However, the same observable space does not identify
entropy throughout $\mathcal B_3$. Consider the branch
widths
\[
    \mathbf a=\left(\frac12,\frac12\right),
    \qquad
    \mathbf c=\left(\frac23,\frac16,\frac16\right).
\]
Both have the same second power sum:
\[
    \sum_k a_k^2=\frac14+\frac14=\frac12,
    \qquad
    \sum_k c_k^2=\frac49+\frac1{36}+\frac1{36}
                =\frac12.
\]
Hence
\[
    K_{U_2}(B_{\mathbf a})
    =K_{U_2}(B_{\mathbf c})
    =\frac12 I_{U_2}.
\]
Nevertheless, their entropies differ:
\[
    h_\mu(B_{\mathbf a})=\log 2,
    \qquad
    h_\mu(B_{\mathbf c})
    =\log 2+\frac13\log\left(\frac{27}{16}\right).
\]
Thus, while the second power sum suffices to recover
the widths of a two-branch map, it does not determine
the widths or entropy when three branches are permitted.
The ability of a given observable space to identify
entropy therefore depends on the admissible branch
complexity.

A further reduction in dimension is possible by combining
observables from the two coordinates. Since our observable space
is complex, a single compression entry can contain two real
quantities. This allows multiple power sums to be recovered
from one observable.

\begin{proposition}[A reduced-dimensional identifying space]
\label{prop:baker-reduced-dimension}
For $j\geq1$, define
\[
    \psi_j(x,y)
    :=\frac{L_j(x)+iL_j(y)}{\sqrt{2}}.
\]
For $r\geq2$, let
\[
    J_r:=\{1\}\cup\{3,\ldots,r-1\},
    \qquad
    \widetilde V_r
    :=\operatorname{span}\{\psi_j:j\in J_r\},
\]
where the second set is empty when $r\leq3$.
Then
\[
    \dim\widetilde V_r=\max\{1,r-2\},
    \qquad
    \widetilde V_r\cap V_r=\{0\}.
\]
Moreover, $\widetilde V_r$ identifies the multiset of branch
widths, and hence entropy, throughout $\mathcal B_r$.
\end{proposition}

\begin{proof}
Let $B_{\mathbf a}\in\mathcal B_r$, and write
\[
    d_j:=\sum_{k=1}^s a_k^{j+1},
    \qquad j\geq0.
\]
The strategy is to recover the quantities
$d_0,\ldots,d_{r-1}$ from the compression on
$\widetilde V_r$. As established in the proof of
Theorem~\ref{thm:baker-entropy-identification},
these quantities uniquely determine the multiset of
branch widths, and hence determine the entropy of the baker map. Since the
branch widths sum to one, $d_0=1$ is known a priori,
and it suffices to recover $d_1,\ldots,d_{r-1}$.

We first show that the real part of the diagonal
compression entry corresponding to $\psi_j$ determines
$d_j$. The key observation is that the imaginary part
of the entry corresponding to $\psi_1$ also determines
$d_2$. Thus, the single observable $\psi_1$ provides
the information that would otherwise require both
$\psi_1$ and $\psi_2$. This allows us to omit $\psi_2$
from the identifying space when $r\geq3$, while
retaining all the information necessary to recover
the multiset of branch widths.

The functions $\psi_j$ form an orthonormal family, since
the polynomials $L_j$, $j\geq1$, are orthonormal and have
zero mean. In particular, the stated dimension follows
from the definition of $J_r$. Furthermore, a nonzero
linear combination of the $\psi_j$ has a nonzero component
depending only on $y$, so it cannot belong to $V_r$.
Thus $\widetilde V_r\cap V_r=\{0\}$.

As in Theorem~\ref{thm:baker-entropy-identification},
\[
    \langle K_{B_{\mathbf a}}L_j(x),L_j(x)\rangle
    =
    \langle K_{B_{\mathbf a}}L_j(y),L_j(y)\rangle
    =d_j.
\]
Since the polynomials are real-valued, the cross terms
involving $L_j(x)$ and $L_j(y)$ contribute only to the
imaginary part of the compression entry. Consequently,
\[
    \operatorname{Re}
    \langle K_{B_{\mathbf a}}\psi_j,\psi_j\rangle
    =d_j.
\]

We next examine the imaginary part of the diagonal
compression entry corresponding to $\psi_1$. Write
$u=L_1(x)$ and $v=L_1(y)$, so that
$\psi_1=(u+iv)/\sqrt{2}$. Expanding the inner product gives
\begin{align*}
    \langle K_{B_{\mathbf a}}\psi_1,\psi_1\rangle
    &=
    \frac12\left(
        \langle K_{B_{\mathbf a}}u,u\rangle
        +\langle K_{B_{\mathbf a}}v,v\rangle
    \right)\\
    &\quad+
    \frac{i}{2}\left(
        \langle K_{B_{\mathbf a}}v,u\rangle
        -\langle K_{B_{\mathbf a}}u,v\rangle
    \right).
\end{align*}
It therefore remains to evaluate the two cross terms.

Since $K_{B_{\mathbf a}}u$ depends only on $x$ and
$L_1$ has zero mean, we have
\[
    \langle K_{B_{\mathbf a}}u,v\rangle
    =
    \left(\int_0^1 (K_{B_{\mathbf a}}u)(x)\,dx\right)
    \left(\int_0^1 L_1(y)\,dy\right)
    =0.
\]
For the other cross term, recall that on the $k$th
branch of the baker map,
\[
    (K_{B_{\mathbf a}}v)(x,y)
    =L_1(b_k+a_ky),
    \qquad x\in[b_k,b_k+a_k).
\]
Decomposing the integral over the branch intervals
and separating the variables gives
\begin{align*}
    \langle K_{B_{\mathbf a}}v,u\rangle
    &=
    \sum_{k=1}^s
    \int_{b_k}^{b_k+a_k}\int_0^1
        L_1(b_k+a_ky)L_1(x)\,dy\,dx \\
    &=
    \sum_{k=1}^s
    \left(\int_0^1 L_1(b_k+a_ky)\,dy\right)
    \left(\int_{b_k}^{b_k+a_k}L_1(x)\,dx\right).
\end{align*}
Set $m_k=b_k+a_k/2$, the midpoint of the $k$th
branch interval. Using $L_1(t)=\sqrt{12}(t-1/2)$,
we obtain
\[
    \int_0^1 L_1(b_k+a_ky)\,dy
    =\sqrt{12}\left(m_k-\frac12\right)
\]
and
\[
    \int_{b_k}^{b_k+a_k}L_1(x)\,dx
    =\sqrt{12}\,a_k\left(m_k-\frac12\right).
\]
Consequently,
\[
    \langle K_{B_{\mathbf a}}v,u\rangle
    =12\sum_{k=1}^s a_k
        \left(m_k-\frac12\right)^2.
\]

To express this quantity in terms of $d_2$,
consider the second central moment of $[0,1)$.
Since the branch intervals partition $[0,1)$,
\[
    \frac1{12}
    =\int_0^1\left(x-\frac12\right)^2\,dx
    =\sum_{k=1}^s
        \int_{b_k}^{b_k+a_k}
            \left(x-\frac12\right)^2\,dx.
\]
On each branch interval, we may write
\[
    \left(x-\frac12\right)^2
    =(x-m_k)^2
    +2(x-m_k)\left(m_k-\frac12\right)
    +\left(m_k-\frac12\right)^2.
\]
By symmetry about the midpoint $m_k$, the integral
of the middle term vanishes. Thus
\begin{align*}
    \int_{b_k}^{b_k+a_k}
        \left(x-\frac12\right)^2\,dx
    &=
    \int_{-a_k/2}^{a_k/2}t^2\,dt
    +a_k\left(m_k-\frac12\right)^2 \\
    &=
    \frac{a_k^3}{12}
    +a_k\left(m_k-\frac12\right)^2.
\end{align*}
Summing over the branches and rearranging yields
\[
    12\sum_{k=1}^s a_k
        \left(m_k-\frac12\right)^2
    =1-\sum_{k=1}^s a_k^3
    =1-d_2.
\]
It follows that
\[
    \langle K_{B_{\mathbf a}}v,u\rangle=1-d_2.
\]
Combining the expressions for the real and imaginary
parts, we conclude that
\[
    \langle K_{B_{\mathbf a}}\psi_1,\psi_1\rangle
    =d_1+\frac{i}{2}(1-d_2).
\]

Thus, the diagonal compression entry corresponding
to $\psi_1$ determines both $d_1$ and $d_2$.
When $r\geq4$, the real parts of the diagonal
compression entries corresponding to
$\psi_3,\ldots,\psi_{r-1}$ determine the remaining
quantities $d_3,\ldots,d_{r-1}$. For $r=2$ and $r=3$,
the entry corresponding to $\psi_1$ alone supplies
all the required quantities, since $d_0=1$.

In every case, the compression on $\widetilde V_r$
determines $d_0,\ldots,d_{r-1}$. By the reconstruction
argument in the proof of
Theorem~\ref{thm:baker-entropy-identification},
these quantities uniquely determine the multiset of
branch widths, and hence the entropy of the baker map.
\end{proof}

The proposition shows, in particular, that a single
complex-valued observable identifies the multiset of
branch widths, and hence entropy, throughout
$\mathcal B_3$. Indeed, for
\[
    \psi_1(x,y)
    =\frac{L_1(x)+iL_1(y)}{\sqrt{2}},
\]
the compression on $\operatorname{span}\{\psi_1\}$
is multiplication by the complex scalar
\[
    \lambda=d_1+\frac{i}{2}(1-d_2).
\]
It follows that
\[
    d_1=\operatorname{Re}\lambda,
    \qquad
    d_2=1-2\operatorname{Im}\lambda.
\]
Together with $d_0=1$, Newton's identities yield
the polynomial
\[
    t^3-t^2+\frac{1-d_1}{2}t
       -\frac{1-3d_1+2d_2}{6}.
\]
The nonzero roots of this polynomial, counted with
multiplicity, are precisely the branch widths, with
zero roots accounting for the case of fewer than
three branches.

To formulate the dimension question, define
\[
    d_{\min}(r):=
    \min\left\{
      \dim V:
      V\subset L^2(X,\mu)\text{ identifies entropy
      throughout }\mathcal B_r
    \right\}.
\]
This minimum is well-defined by
Theorem~\ref{thm:baker-entropy-identification}.
Since $\mathcal B_r$ contains maps with different
entropies, a zero-dimensional space cannot identify
entropy. Proposition~\ref{prop:baker-reduced-dimension}
therefore gives
\[
    d_{\min}(2)=d_{\min}(3)=1,
\]
and
\[
    1\leq d_{\min}(r)\leq r-2,
    \qquad r\geq4.
\]
These bounds do not establish the minimal dimension
for $r\geq4$. In particular, identifying entropy may
require less information than recovering the complete
multiset of branch widths.

The examples show that an identifying observable space
need not contain the original polynomial space $V_r$,
nor be Koopman invariant. What matters is whether the
finite compression retains enough information to
distinguish the possible entropy values within the
admissible class. Recovering the first $r$ power sums
is one sufficient mechanism, but need not be necessary.

\subsection{The role of the admissible class}

The baker-map result can be compared with the negative result of
Section~4 without changing the range of possible entropy values.
For $r\geq2$, define
\[
    \mathcal C_{\leq\log r}
    :=\{T\in\operatorname{Aut}(X,\mu):
              0\leq h_\mu(T)\leq\log r\}.
\]

\begin{corollary}[Entropy identification on two classes]
\label{cor:baker-class-comparison}
For every $r\geq2$, the following hold.
\begin{enumerate}
    \item The entropies realized by $\mathcal B_r$ are exactly
    $[0,\log r]$.
    \item For every finite-dimensional $V\subset L^2(X,\mu)$,
    there is an operator $M_V:V\to V$ such that
    \[
        \{h_\mu(T):T\in\mathcal C_{\leq\log r},\
                      K_V(T)=M_V\}=[0,\log r].
    \]
    \item The fixed space $V_r$ identifies entropy throughout
    $\mathcal B_r$.
\end{enumerate}
\end{corollary}

\begin{proof}
For every $B_{\mathbf a}\in\mathcal B_r$ with $s$ branches,
Proposition~\ref{prop:baker-entropy} gives
\[
    h_\mu(B_{\mathbf a})
    =-\sum_{k=1}^s a_k\log a_k
    \leq \log s\leq\log r.
\]
The uniform $r$-branch widths attain entropy $\log r$.
To see that every intermediate value is attained, consider
the family of widths
\[
    \left(t+\frac{1-t}{r},
    \frac{1-t}{r},\ldots,\frac{1-t}{r}\right),
    \qquad 0\leq t<1.
\]
Their entropy is a continuous function of $t$, equal to
$\log r$ at $t=0$ and tending to zero as $t\to1$.
By the intermediate value theorem, every entropy in
$(0,\log r]$ is attained. The one-branch identity has
entropy zero, proving the first assertion. The second assertion follows from the entropy-bounded
conclusion of Theorem~\ref{thm:universal-entropy-ambiguity}
with $H=\log r$, and the third follows from
Theorem~\ref{thm:baker-entropy-identification}.
\end{proof}

The two admissible classes realize the same range
of entropy values, but differ in what can be
identified from a finite Koopman model. Within
$\mathcal B_r$, an appropriately chosen observable
space allows the compression to recover the branch
widths and hence the entropy. The corresponding
identification fails throughout
$\mathcal C_{\leq\log r}$ for every finite-dimensional
observable space. Thus, the positive result depends
on the geometric restrictions defining the baker
class, rather than on an a priori bound on entropy.

The results also distinguish the existence of an
identifying observable space from identification by
an arbitrary space of the same dimension. The
counterexamples above show that the choice of
observables matters, while
Proposition~\ref{prop:identification-monotonicity}
ensures that identification is preserved under
enlargement. Finally, the negative constructions of
Section~4 are nonergodic, whereas nontrivial baker
maps are mixing. The present results therefore do
not settle whether entropy can be identified
throughout intermediate classes, such as the class
of mixing automorphisms.

\section{Discussion and open problems}

\subsection{Implications of the main results}

The results of this paper demonstrate that the dynamical information
contained in a finite Koopman model depends jointly on the admissible
class of transformations, the choice of observable space, and the
dynamical quantity of interest. Even when a finite Koopman model is
known exactly, the extent to which it describes the underlying
dynamics can vary considerably.

The results of Sections~3 and~5 illustrate two distinct mechanisms
through which dynamical information can be identified. In Section~3,
identification follows from the relationship between the finite
Koopman model and the full Koopman operator. The peripheral
eigenfunctions of the compression are genuine eigenfunctions of the
Koopman operator, and consequently describe observable dynamics that
are shared by every compatible transformation. This provides a means
of identifying invariant observable dynamics without imposing
additional assumptions on the admissible class. When the underlying
transformation is ergodic, these observables also determine a common
compact rotation factor.

In contrast, the identification mechanism in Section~5 relies on the
structure of the admissible class and observable space $V$. The eigenvalues of the polynomial
compression for a nontrivial baker map, other than the eigenvalue
associated with the constant observable, do not belong to the
spectrum of the full Koopman operator. Nevertheless, these eigenvalues
encode geometric information about the transformation and determine
its entropy. Thus, a finite Koopman model can contain meaningful
dynamical information even when its spectral properties do not
directly correspond to those of the full Koopman operator. This is consistent with results showing that EDMD eigenvalues can encode correlation-decay information on appropriate function spaces even when they do not approximate the $L^2$-Koopman spectrum~\cite{AkindjiEtAl2026,Wormell2025}. The identification question posed here concerns the information these eigenvalues carry about the underlying transformation.

The importance of the admissible class is further demonstrated by
the contrasting entropy results of Sections~4 and~5. While no
finite-dimensional observable space identifies entropy throughout
the class of finite-entropy automorphisms of the square, entropy is
identified by a fixed polynomial space on the class of generalized
affine baker maps with a bounded number of branches. Moreover,
Corollary~5.4 shows that this distinction persists even when the two
admissible classes realize the same range of entropy values. It is
the additional structure imposed on the transformations, rather
than an a priori restriction on the quantity of interest, that
enables identification in this example.

Finally, the results of Section~5.3 demonstrate that the dimension of
the observable space alone is not an adequate measure of its ability
to identify dynamical quantities. Distinct observable spaces, even
those with trivial intersection, may identify the same quantity,
while arbitrarily large observable spaces may fail to do so.
These observations suggest that the construction of finite Koopman
models should be considered in relation to the particular dynamical
information one seeks to recover.

\subsection{Open problems}

The results of this paper address several instances of dynamical
identification, but leave open a number of questions concerning the
relationship between finite Koopman models and the dynamics they
represent. We describe several directions for further investigation.

\paragraph{Prevalence of dynamical ambiguity.}
The negative result of Section~4 establishes that, for every
finite-dimensional observable space, there exist finite Koopman
models that are compatible with transformations of every finite
nonnegative entropy. However, this does not establish how frequently
such ambiguity occurs among all realizable finite models.

For an admissible class $\mathcal C$ and a finite-dimensional
observable space $V$, define
\[
    \mathcal M_V(\mathcal C)
    :=
    \{K_V(T):T\in\mathcal C\}.
\]
For a dynamical quantity $q:\mathcal C\to\mathcal Q$ and a model
$M\in\mathcal M_V(\mathcal C)$, consider the set
\[
    \mathcal Q_V(M)
    :=
    \{q(T):T\in\mathcal C,\ K_V(T)=M\}.
\]
Identification corresponds to the case in which
$\mathcal Q_V(M)$ consists of a single element. More generally,
the structure of this set describes the ambiguity associated with
the finite model $M$.

In the case of entropy, Corollary~4.5 establishes universal entropy
ambiguity on a relatively open and dense subset of $\mathcal A_V$.
However, the relationship between $\mathcal A_V$ and the full set
$\mathcal M_V(\mathcal C_{\mathrm{fin}})$ remains unclear.
Although zero entropy is generic in the space of
measure-preserving automorphisms equipped with the weak
topology~\cite{Rokhlin1959,Bowen2016}, this does not resolve
the question of genericity in the space of finite Koopman
models. Is entropy ambiguity generic, in an appropriate
topological sense, among realizable finite Koopman models? Conversely, can one
characterize the finite models that identify entropy? More weakly,
can a finite model identify whether a transformation has positive
entropy without determining its precise value? Understanding how
the answers to these questions depend on $V$ would provide a more
complete description of the limitations of finite Koopman models.

\paragraph{The role of the admissible class.}
There is a substantial gap between the admissible classes considered
in Sections~4 and~5. The transformations constructed in the proof
of Theorem~4.4 are nonergodic, whereas the nontrivial generalized
affine baker maps considered in Section~5 are mixing. It remains
to determine whether entropy can be identified throughout
intermediate classes, such as the classes of ergodic, weakly mixing,
or mixing automorphisms.

Similarly, one may ask whether imposing geometric or regularity
assumptions on the transformations, such as smoothness or
hyperbolicity, changes what can be identified from a finite Koopman
model. More generally, given a dynamical quantity $q$, what
assumptions on the admissible class are sufficient to enable
identification by a finite-dimensional observable space? Of particular interest is determining which structural properties
of an admissible class are responsible for identification, rather
than establishing identification on increasingly specialized
families of transformations.

\paragraph{Identification beyond measure-preserving dynamics.}
Throughout this paper, we have restricted our attention to
measure-preserving transformations acting on $L^2(X,\mu)$.
However, the notion of dynamical identification does not
fundamentally depend on measure preservation, or even on the
choice of a Hilbert space of observables. One may formulate
analogous identification problems for other classes of
transformations and other spaces of observables, provided that
the associated Koopman operators and their finite-dimensional
representations are well defined.

Measure preservation plays an important role in several of
our results, particularly through the isometric structure of
the Koopman operator. It is therefore natural to ask which
identification results extend to more general classes of
dynamical systems, which require fundamentally different
arguments, and whether other structures of the Koopman operator
give rise to alternative mechanisms for identification.

Of particular interest are dissipative dynamical systems,
for which one may wish to identify properties such as the
existence and stability of attractors, basins of attraction,
asymptotic behavior, or causal relationships between components
of the system. Koopman eigenfunctions and time averages have
already been used to study global stability and invariant sets
in dissipative systems~\cite{MauroyMezic2016,SusukiMezic2020}.
More recently, Koopman representations have been used to
characterize causal mechanisms in nonlinear dynamical systems
and to develop computational methods for causal
discovery~\cite{RupeEtAl2024,NathanielEtAl2025}.
Extending the identification framework to these settings
would substantially broaden the range of dynamical questions
and applications to which it applies.

\paragraph{Construction of identifying observable spaces.}
Even when a dynamical quantity is identifiable by some
finite-dimensional observable space, it remains to determine how
such a space should be constructed. One possible measure of the
difficulty of identification is the smallest dimension of an
identifying space. Generalizing the quantity introduced in
Section~5.3, define
\[
    d_{\min}(\mathcal C,q)
    :=
    \inf\left\{
        \dim V:
        \begin{array}{l}
            V\subset\mathcal H,\ \dim V<\infty,\\
            V\text{ identifies }q\text{ throughout }\mathcal C
        \end{array}
    \right\},
\]
with the convention that $d_{\min}(\mathcal C,q)=\infty$ when
no finite-dimensional identifying space exists.

The results of Sections~4 and~5 show that
\[
    d_{\min}(\mathcal C_{\mathrm{fin}},h_\mu)=\infty,
    \qquad
    d_{\min}(\mathcal B_2,h_\mu)
    =
    d_{\min}(\mathcal B_3,h_\mu)
    =1.
\]
For the baker class $\mathcal B_r$ with $r\geq 4$, the minimum
identifying dimension remains undetermined by the present results.

Beyond determining the minimum dimension, one may seek to
characterize identifying observable spaces or develop systematic
methods for their construction. In applications, the available
observables may be restricted by the quantities that can be measured
or computed. It is therefore also of interest to determine whether
identifying spaces can be constructed subject to such restrictions,
and whether a single observable space can be chosen to identify
several dynamical quantities simultaneously. These questions suggest an alternative objective for the
construction of observable dictionaries in data-driven Koopman
methods. Rather than selecting observables solely to improve the
approximation of the Koopman operator or to obtain approximately
invariant subspaces~\cite{HaseliCortes2023,HaseliCortes2025}, one could select observables according to their ability to identify particular dynamical quantities.

\paragraph{Identification of other dynamical quantities.}
Although entropy serves as the principal example in this paper,
the identification framework is not specific to entropy.
Natural quantities to investigate include Lyapunov exponents,
rates of correlation decay, invariant sets, ergodic decompositions,
and spectral properties of the Koopman operator. There are existing
Koopman and transfer-operator approaches to several of these
quantities~\cite{Mezic2005,SlipantschukBandtlowJust2013,
ArbabiMezic2017,ColbrookTownsend2024}.
Beyond these classical dynamical quantities, operator-theoretic
methods have been used to identify coherent structures and
transport barriers in fluid flows~\cite{FroylandEtAl2007},
diagnose instabilities in power systems~\cite{SusukiMezic2012},
discover causal relationships in nonlinear dynamical
systems~\cite{RupeEtAl2024,NathanielEtAl2025}, and develop
early warning indicators of tipping
phenomena~\cite{MiyauchiEtAl2026,NathanielEtAl2026}.
These applications motivate corresponding identification
problems: under what assumptions do finite Koopman models
contain sufficient information to establish the dynamical
properties of interest?

For example, Section~3 provides finite certificates for the failure
of ergodicity and weak mixing. Under what assumptions, if any,
can finite Koopman models instead establish that these properties
hold? Similarly, the invariant observable dynamics identified in
Section~3 give rise to compact rotation factors in the ergodic
setting. Can other types of dynamical factors be identified without
requiring the observable space to contain an invariant subspace
that generates the factor? A broader investigation of such quantities would help distinguish
the dynamical properties that are particularly amenable to
identification through finite Koopman models from those that
require substantially different representations of the dynamics.

\paragraph{Stability of identification.}
Throughout this paper, identification is formulated in terms of
exact equality of finite Koopman models. In applications, however,
one typically has access only to an approximation of the exact
compression. Consequently, even when a dynamical quantity is
identified by a finite Koopman model, it remains to determine
whether the quantity can be recovered reliably from approximations
of that model.

Suppose that the range $\mathcal Q$ of a dynamical quantity $q$
is equipped with a metric $d_{\mathcal Q}$. A natural question is
whether there exists a function
$\omega:[0,\infty)\to[0,\infty)$, with
$\omega(\varepsilon)\to 0$ as $\varepsilon\to 0$, such that
\[
    \|K_V(T)-K_V(S)\|\leq\varepsilon
    \quad\Longrightarrow\quad
    d_{\mathcal Q}(q(T),q(S))
    \leq\omega(\varepsilon)
\]
for all $S,T\in\mathcal C$. Such an estimate would provide a
uniformly stable form of identification throughout the admissible
class.

The tools used in Section~4 already imply a strong instability
result for entropy on $\mathcal C_{\mathrm{fin}}$. Indeed, for
every finite-dimensional observable space $V$, every
$T\in\mathcal C_{\mathrm{fin}}$, every $\varepsilon>0$, and
every $h\in[0,\infty)$, there exists
$S\in\mathcal C_{\mathrm{fin}}$ satisfying
\[
    \|K_V(T)-K_V(S)\|<\varepsilon,
    \qquad
    h_\mu(S)=h.
\]
To see this, fix an aperiodic automorphism $R_h$ of entropy $h$.
By Halmos's conjugacy lemma, its conjugacy class is dense in
$\operatorname{Aut}(X,\mu)$ in the weak topology. Since entropy
is invariant under conjugacy and the map
$S\mapsto K_V(S)$ is continuous in this topology, the assertion
follows.

Thus, while Theorem~4.4 establishes exact entropy ambiguity for
a particular family of finite Koopman models, arbitrarily large
entropy ambiguity occurs in every neighborhood of every realizable
finite model on $\mathcal C_{\mathrm{fin}}$. In particular,
even if entropy is identified at a particular transformation,
this identification is not stable with respect to perturbations
of its finite Koopman model within the admissible class.

In contrast, a qualitative uniform stability result follows from
the identification mechanism on the baker class $\mathcal B_r$.
Indeed, the padded and ordered branch widths belong to a compact
simplex of ordered probability vectors, and the map taking these
widths to their first $r$ power sums is continuous and injective.
Its inverse on its image is therefore continuous. Since entropy
is a continuous function of the branch widths, it follows that
entropy is a uniformly continuous function of the polynomial
compression $K_{V_r}(B_{\mathbf a})$ on this class.
Obtaining quantitative estimates for this dependence, particularly
as the number of branches increases, is a further question.

More generally, when exact or stable identification is not
possible, one may ask whether finite Koopman models nevertheless
provide useful bounds on a dynamical quantity. For instance,
given an approximate finite model $M$ and an error tolerance
$\varepsilon$, one could investigate the set
\[
    \{q(T):T\in\mathcal C,\
        \|K_V(T)-M\|\leq\varepsilon\}.
\]
Characterizing such sets would provide a means of quantifying
the uncertainty about the underlying dynamics that remains after
constructing a finite Koopman model.

\subsection{Toward a theory of finite Koopman modeling}

Much of the development of computational Koopman theory has
concerned the problem of constructing finite-dimensional
approximations of the Koopman operator. This includes the
development of data-driven approximation methods, the selection
of observable dictionaries, and the analysis of convergence as
the number of observations or the dimension of the observable space increases~\cite{BruntonEtAl2022,WilliamsEtAl2015,KordaMezic2018,HaseliCortes2023,ColbrookTownsend2024}. These developments address the important
question of how the Koopman operator can be approximated in
practice.

However, in many applications the Koopman operator itself is not
the ultimate object of interest. Rather, it is introduced as a
means of understanding some aspect of the underlying dynamical
system. From this perspective, constructing a finite approximation
of the Koopman operator is an intermediate step, and the utility
of the resulting model depends on what can be learned from it.
The ability to approximate the Koopman operator does not, by
itself, establish whether a particular dynamical quantity can
be recovered from the approximation.

The identification problem considered in this paper suggests a
complementary approach to the construction and analysis of finite
Koopman models. Rather than beginning with a finite approximation
of the Koopman operator and subsequently asking what dynamical
information can be extracted from it, one may begin with a
particular question about the underlying dynamics. Given the
quantity of interest and the available knowledge of the dynamical
system, one can then ask whether an observable space exists for
which the resulting finite Koopman model contains sufficient
information to answer that question.

For a proposed use of a finite Koopman model, this perspective
leads to several questions:
\begin{enumerate}
    \item What dynamical information is one attempting to recover?
    \item What assumptions on the underlying dynamics are available
          and justified in the application of interest?
    \item Does there exist a finite-dimensional observable space
          that identifies the desired information under these
          assumptions, and how can such a space be constructed?
    \item Can the desired information be reliably recovered from
          approximations of the resulting finite Koopman model?
\end{enumerate}
Resolving these questions would provide a mathematical justification
for particular uses of finite Koopman models, as well as establish
limitations on their use when the available information is
insufficient.

There is also a further question concerning the utility of the
Koopman representation itself. Establishing that a dynamical
quantity can be identified from a finite Koopman model does not
necessarily establish that the finite Koopman model is a preferable
representation for recovering that quantity. One should also ask
whether the Koopman representation offers advantages, either
mathematical or computational, over alternative representations
of the dynamics or methods for estimating the quantity directly.

We therefore advocate for a complementary direction of research
in Koopman theory, centered on establishing and characterizing
the uses of finite Koopman models. Such a theory would address
not only how these models can be constructed, but also which
questions about dynamical systems they can answer, under what
assumptions they can answer them, and when their use offers an
advantage over alternative approaches. Developing this understanding
is important for establishing the broader utility of finite
Koopman models in applications, and for guiding the development
of computational methods toward the dynamical information one
ultimately seeks to recover.

\section*{Acknowledgments}
This work was supported by the LDRD program of Los Alamos National Laboratory under project number 20260103ER. Los Alamos National Laboratory is operated by Triad National Security, LLC, for the National Nuclear Security Administration of U.S. Department of Energy (Contract No. 89233218CNA000001).

\section*{AI Disclosure}

Tools from OpenAI were used throughout the development of this paper to explore mathematical ideas, suggest and refine proof strategies, identify potential counterexamples, and locate relevant literature. It was also used to assist with the exposition and revision of the manuscript, as well as generate Figure \ref{fig:baker-maps}. All mathematical arguments and results presented in the paper have been reviewed and verified by the authors.

\bibliographystyle{plain}
\bibliography{bibliography}

\end{document}